\documentclass[11pt,twoside, a4paper, english, reqno]{amsart}
\usepackage{lmodern}
\usepackage[figuresright]{rotating}
\usepackage[dvips]{epsfig}
\usepackage{amsfonts}

\usepackage{amscd}
\usepackage{a4wide}
\usepackage{amssymb}
\usepackage{amsthm}
\usepackage{comment}
\usepackage{amsmath}
\usepackage{bm} 
\usepackage{rotating}
\usepackage{makecell}
\usepackage{booktabs}
\usepackage{array}
\usepackage{rotating}
\usepackage{array}
\usepackage{pdflscape}
\usepackage{graphicx}
\usepackage{array}
\usepackage{rotating}
\usepackage{graphicx}
\usepackage{longtable}
\usepackage{pdflscape}
\usepackage{adjustbox}
\usepackage{array}
\usepackage{booktabs}
\usepackage{latexsym}
\usepackage{adjustbox}
\usepackage[a4paper,inner=2cm,outer=2cm,top=3cm,bottom=3cm]{geometry}
\usepackage{upref}
\usepackage{enumerate}
\usepackage{xcolor}
\usepackage{subcaption}
\usepackage{mathtools}
\usepackage[ocgcolorlinks, linkcolor=blue,citecolor=blue,urlcolor=blue]{hyperref}
\usepackage[foot]{amsaddr}

\newtheorem{theorem}{Theorem}[section]
\newtheorem{proposition}[theorem]{Proposition}
\newtheorem{lemma}[theorem]{Lemma}
\newtheorem{definition}[theorem]{Definition}
\newtheorem{example}[theorem]{Example}
\newtheorem{remark}[theorem]{Remark}
\newtheorem{corollary}[theorem]{Corollary}   
\numberwithin{figure}{section}
\numberwithin{table}{section}
\allowdisplaybreaks

 \mathtoolsset{showonlyrefs}

\numberwithin{equation}{section} \allowdisplaybreaks
\usepackage[normalem]{ulem}		
\usepackage{cancel}
\title[On $R_{u^2,p^m}$-Double Skew Polycyclic Codes and their Gray images]{On $R_{u^2,p^m}$-Double Skew Polycyclic Codes and their Gray images}
\author[S. Antil and M. Khan]
		{Seema Antil and Manju Khan}	
		\date{}
		\address[]{  Department of Mathematics,  Indian Institute of Technology Ropar, Rupnagar, Punjab-140001, INDIA\\
            }
		
		\email[]{\tt\ seema.22maz0010@iitrpr.ac.in, manju@iitrpr.ac.in}

\begin{document}
\begin{abstract}
Let $p$ be a prime and $m\in\mathbb{Z}_{>0}$.
In this paper, we investigate double skew polycyclic
codes of length $n_1+n_2$ over the finite chain ring
$R_{u^2,p^m}=\mathbb{F}_{p^m}+u\mathbb{F}_{p^m}$,
where $u^2=0$. These codes are viewed as left
$R_{u^2,p^m}[x;\Theta]$-submodules of
$\frac{R_{u^2,p^m}[x;\Theta]}{\langle f_1(x)^{j_1}\rangle}
\times
\frac{R_{u^2,p^m}[x;\Theta]}{\langle f_2(x)^{j_2}\rangle}$,
where $\Theta$ is an automorphism satisfying
$\Theta(u)=u$ and $f_i(x)$ are monic central
polynomials with $n_i=j_i\deg f_i(x)$, for $i=1,2$.
We determine their generator polynomials, characterize
their separability, obtain minimal generating sets, and
derive the generator polynomials of their annihilator duals. We establish sufficient conditions for
the LCD property in terms of linear complementary
pairs. Furthermore, we obtain generator matrices of
their Gray images and characterize the Gray-LCD
property in the separable case. Several examples
illustrate the theoretical results.

\vspace{0.2 cm}

\vspace{0.2 cm}
\end{abstract}
\maketitle

	\section{Introduction}
In classical coding theory, polycyclic codes are an important generalization of cyclic codes, and constacyclic codes have a rich algebraic structure that supports efficient encoding and decoding. 
Hammons et al. in ~\cite{hammons1994z} came up with an innovation, demonstrating that several well-known nonlinear binary codes are equivalent, via the Gray map, to linear codes over the ring \(\mathbb{Z}_{4}\). This result stimulated significant interest in linear codes over finite rings and led to extensive research on various classes of constacyclic codes.
 
Double polycyclic codes constitute an important class of
error-correcting codes whose coordinate positions are partitioned
into two blocks, possibly of different lengths. 
Their rich algebraic structure makes them valuable in coding theory, combinatorial mathematics, cryptography, and communication systems. They have also attracted considerable attention for their applications in data security, particularly in steganography. Borges et al.~\cite{borges2010z2z4} introduced
$\mathbb{Z}_{2}\mathbb{Z}_{4}$-additive codes, whose coordinates are
partitioned into binary and quaternary parts, and studied their generator
matrices and duality. Borges et al.~\cite{borges2018z} investigated the generators and duals of $\mathbb{Z}_{2}$-double cyclic codes, which can be viewed as generalized quasi-cyclic codes of index two introduced by Siap and Kulhan~\cite{siap2005structure}. Gao et al. \cite{gao2016double} studied double cyclic codes over \(\mathbb{Z}_{4}\), thereby extending the theory of cyclic codes to the double setting.  Dinh et al. \cite{dinh2021f2rs} considered $\mathbb{F}_2RS$-cyclic codes over finite chain rings and demonstrated their applications to the construction of optimal quantum codes. Since polycyclic codes generalize constacyclic codes by replacing the modulus
$x^{n}-1$ with a more general polynomial, it is natural to extend the
double-block framework from cyclic codes to polycyclic codes. In this
direction, Wu et al.~\cite{wu2022z} introduced
$\mathbb{Z}_{2}\mathbb{Z}_{4}$-additive polycyclic codes as
$\mathbb{Z}_{2}[x]$-submodules of an appropriate product module and investigated their algebraic
structure. In recent years, the study of the asymptotic behaviour of
double codes has attracted considerable attention from researchers. Gao and
Hou~\cite{gao2020asymptotically} proved that
$\mathbb{Z}_{4}$-double cyclic codes are asymptotically good. Fan and Liu~\cite{fan2023double} constructed double
constacyclic codes over two finite commutative chain rings and
established their asymptotic goodness using a probabilistic approach.
These results indicate that double codes combine a rich algebraic
structure with promising asymptotic performance. 

The use of skew polynomial rings extends the algebraic description of
cyclic, constacyclic, and polycyclic codes to a non-commutative
setting. Boucher et al.~\cite{BGU07} applied the ring
\(\mathbb{F}_{p^{m}}[x;\theta]\), determined by an automorphism
\(\theta\) of \(\mathbb{F}_{p^{m}}\), to the construction of skew
cyclic codes over finite fields. This approach was later adapted to
skew constacyclic and skew polycyclic codes over several families of
finite rings; for more details, see
\cite{JLU12, HS23, CAMK26, BMO26}. In this direction, Aydo\u{g}du et al. \cite{aydougdu2022double} introduced double skew cyclic codes over finite fields \(\mathbb{F}_{q}\), where \(q\) is a prime power. Later, Singh et al. \cite{singh2026double} extended this study to double skew cyclic codes over the finite ring \(\mathbb{F}_{q}+v\mathbb{F}_{q}\), where \(v^{2}=v\). Recently, Juan et al.~\cite{li2026skew} studied skew polycyclic codes over $\mathbb{F}_{q}R$.  

 Motivated by these developments and the generalization offered by skew polynomial rings, in the present work
we study the algebraic structure of double skew constacyclic codes over
the finite chain ring
$R_{u^2,p^m}=\mathbb{F}_{p^{m}}+u\mathbb{F}_{p^{m}}$, where $u^{2}=0$,
where \(p\) is a prime and \(m\in\mathbb{Z}_{>0}\).

  \vspace{0.2cm}
 The layout of this paper is as follows:

\begin{enumerate}
    \item \noindent\textbf{Section 2} introduces the basic notation and preliminary concepts used
throughout the paper.

\item \noindent\textbf{Section 3} determines the
generator structure of double skew polycyclic codes over \(R_{u^2,p^m}\), and derives a necessary and sufficient
condition for their separability. We also obtain minimal generating sets over \(R_{u^2,p^m}\) and several examples are included to illustrate the theoretical results in Table~\ref{tab:optimal-gray-images}.

\item \noindent\textbf{Section 4} investigates the annihilator dual of double skew polycyclic codes.

\item \noindent\textbf{Section 5} presents sufficient conditions for a double skew polycyclic code to be LCD using the LCP criteria for
their constituent skew polycyclic codes over \(R_{u^2,p^m}\). We also determine the generator matrices of
their Gray images and characterize the Gray-LCD
property in the separable case. Several illustrative examples are presented in Table~\ref{tab:gray-lcd-polycyclic}.

\item 
\noindent\textbf{Section 6} concludes the paper.
\end{enumerate}

 \section{Preliminaries}

Let $\mathbb{F}_{p^{m}}$ be the finite field of order $p^{m}$, where
$p$ is a prime and $m$ is a positive integer, and let
$R_{u^2,p^m}=\mathbb{F}_{p^{m}}+u\mathbb{F}_{p^{m}},$  $u^{2}=0.$ Then $R_{u^2,p^m}$ is a finite commutative chain ring
of cardinality $p^{2m}$ with the chain of ideals
$\{0\}\subsetneq\langle u\rangle
\subsetneq R_{u^2,p^m},$
where $\langle u\rangle$ is its unique maximal ideal.
An element $a+ub\in R_{u^2,p^m}$ is a unit if and
only if $a\neq0$.
The groups of units of $\mathbb{F}_{p^{m}}$ and $R_{u^2,p^m}$ are denoted by
$\mathbb{F}_{p^{m}}^{*}$ and $R_{u^2,p^m}^{*}$, respectively. Moreover, $\operatorname{Aut}(\mathbb{F}_{p^m})$ and
$\operatorname{Aut}(R_{u^2,p^m})$ denote the automorphism
groups of $\mathbb{F}_{p^m}$ and $R_{u^2,p^m}$, respectively.

\begin{definition}
Let $\Theta\in\operatorname{Aut}(R_{u^2,p^m})$.
The skew polynomial ring $R_{u^2,p^m}[x;\Theta]$ consists
of polynomials of the form
\[
a_0+a_1x+\cdots+a_nx^n,
\qquad a_i\in R_{u^2,p^m},\quad
n\in\mathbb{N}\cup\{0\},
\]
with the usual polynomial addition and multiplication
determined by the rule
\[
xa=\Theta(a)x,\qquad \text{for all }a\in R_{u^2,p^m},
\]
extended by associativity and distributivity.
The set $R_{u^2,p^m}[x;\Theta]$, equipped with these
operations, forms a ring called the skew polynomial ring
over $R_{u^2,p^m}$, and its elements are called skew
polynomials. In general, this ring is non-commutative.
\end{definition}

\begin{lemma}[\cite{HS23}, Lemma 2.2]
For $\theta\in\operatorname{Aut}(\mathbb{F}_{p^m})$
and $\eta\in\mathbb{F}_{p^m}^{*}$, let
\[
\Theta_{\theta,\eta}:R_{u^2,p^m}
\longrightarrow R_{u^2,p^m}
\]
be defined by
\[
\Theta_{\theta,\eta}(a+ub)
=\theta(a)+u\eta\theta(b).
\]
Then $\operatorname{Aut}(R_{u^2,p^m})
=\left\{\Theta_{\theta,\eta}:
\theta\in\operatorname{Aut}(\mathbb{F}_{p^m}),
\ \eta\in\mathbb{F}_{p^m}^{*}\right\}.$
\end{lemma}

Throughout this paper, we take $\eta=1$ and denote
$\Theta_{\theta,1}$ by $\Theta$. Thus,
$\Theta(a+ub)=\theta(a)+u\theta(b),$
where $\theta\in\operatorname{Aut}(\mathbb{F}_{p^m})$.
In particular, $\Theta(u)=u$.

 For
$f(x),g(x)\in R_{u^2,p^m}[x;\Theta]$, we write
$f(x)\mid_{r}g(x)$ if $g(x)=h(x)f(x)$ for some
$h(x)\in R_{u^2,p^m}[x;\Theta]$. Similarly, $f(x)\mid_{\ell}g(x)$ if
$g(x)=f(x)h(x)$. The monic greatest common right and left divisors are
denoted by $\gcd_{r}$ and $\gcd_{\ell}$, respectively.

\begin{proposition}[\cite{McD74}, Lemma XX.4]
\label{prop:right-division}
Let $f(x),g(x)\in R_{u^2,p^m}[x;\Theta]$ such that
the leading coefficient of $f(x)$ is a unit. Then
there exist polynomials $q(x),r(x)\in
R_{u^2,p^m}[x;\Theta]$ such that
\[
g(x)=q(x)f(x)+r(x),
\]
where $r(x)=0$ or $\deg r(x)<\deg f(x)$.
\end{proposition}

\begin{proposition}[\cite{BMO26,JLU12}] \label{prop:central}
 Let $f(x)=x^n-\sum_{i=0}^{n-1}a_i x^i \in R_{u^2,p^m}[x;\Theta], $ then \(f(x)\) is central if and only if \begin{enumerate} \item \(\Theta(a_i)=a_i\) for all \(0\le i\le n-1\); \item \(a_i r=\Theta^i(r)a_i\) for all \(r\in R_{u^2,v^2,p^m}\) and \(0\le i\le n-1\); \item \(\Theta^n=\mathrm{Id}_{R_{u^2,p^m}}\). \end{enumerate} In particular, for \(\lambda\in R_{u^2,p^m}^{*}\), the polynomial \(x^n-\lambda\) is central in \(R_{u^2,p^m}[x;\Theta]\) if and only if \(n\) is a multiple of the order of \(\Theta\) and \(\Theta(\lambda)=\lambda\). Equivalently, \(\langle x^n-\lambda\rangle\) is a two-sided ideal of \(R_{u^2,p^m}[x;\Theta]\). 
\end{proposition}

A code of length \(n\) over \(R_{u^2,p^m}\) is a nonempty subset of
\(R_{u^2,p^m}^{n}\), whose elements are called codewords. If the code is an
\(R_{u^2,p^m}\)-submodule of \(R_{u^2,p^m}^{n}\), then it is said to be linear.
Let \(\Theta\) be an automorphism of $R_{u^2,p^m}$.
 Let $f(x)=x^{n}-\sum_{i=0}^{n-1}a_i x^i
\in R_{u^2,p^m}[x;\Theta]$. Following \cite{BMO26}, an $R_{u^2,p^m}$-linear code $\mathcal C$
of length $n$ is called a skew $(f,\Theta)$-polycyclic code if
$(c_{0},\ldots,c_{n-1})\in\mathcal C$ implies
$\bigl(\Theta(c_{n-1})a_{0},\,
\Theta(c_{0})+\Theta(c_{n-1})a_{1},\ldots,
\Theta(c_{n-2})+\Theta(c_{n-1})a_{n-1}\bigr)
\in\mathcal C.$
Whenever $f(x)$ is central, these codes correspond to the left ideals
of $\frac{R_{u^2,p^m}[x;\Theta]}{\langle f(x)\rangle}.$
In particular, choosing \(f(x)=x^n-\lambda\) gives a skew
\((\lambda,\Theta)\)-constacyclic code of length \(n\) over $R_{u^2,p^m}.$

Throughout this paper, the terms skew polycyclic codes are used as abbreviations for skew \((f,\Theta)\)-polycyclic codes, respectively.

 \subsection{Double Skew Polycyclic Codes}
Motivated by the theory of skew polycyclic codes, we now extend it to double skew polycyclic codes whose coordinate
positions are partitioned into two blocks.
\begin{definition}
Let $\Theta\in\operatorname{Aut}(R_{u^2,p^m})$ and let
$f_1(x)=x^{l_1}-\sum_{i=0}^{l_1-1}a_i x^i,$ and 
$f_2(x)=x^{l_2}-\sum_{j=0}^{l_2-1}b_j x^j$
be two monic skew polynomials in $R_{u^2,p^m}[x;\Theta]$.
Let $\mathcal{C}$ be an $R_{u^2,p^m}$-linear code of
length $l_1+l_2$, whose coordinates are partitioned into
two blocks of lengths $l_1$ and $l_2$, respectively.
Then $\mathcal{C}$ is called a double skew polycyclic code of length $(l_1,l_2)$
with respect to $\Theta$ if $(c_0,c_1,\ldots,c_{l_1-1}\mid
c'_0,c'_1,\ldots,c'_{l_2-1})\in\mathcal{C}$
implies
\[
\begin{aligned}
\Big(&\Theta(c_{l_1-1})a_0,\,
\Theta(c_0)+\Theta(c_{l_1-1})a_1,\ldots,
\Theta(c_{l_1-2})+\Theta(c_{l_1-1})a_{l_1-1}
\mid\\
&\Theta(c'_{l_2-1})b_0,\,
\Theta(c'_0)+\Theta(c'_{l_2-1})b_1,\ldots,
\Theta(c'_{l_2-2})+\Theta(c'_{l_2-1})b_{l_2-1}
\Big)\in\mathcal{C}.
\end{aligned}
\]
\end{definition}
For the remainder of this paper, we assume  the polynomials $f_1(x)$ and $f_2(x)$ are central
in $R_{u^2,p^m}[x;\Theta]$. Then by Proposition~\ref{prop:central}, we have 
$o(\Theta)\mid l_1$, $o(\Theta)\mid l_2$,
\[
\Theta(a_i)=a_i,\qquad a_i r=\Theta^i(r)a_i,
\quad 0\leq i\leq l_1-1,
\]
and
\[
\Theta(b_j)=b_j,\qquad b_j r=\Theta^j(r)b_j,
\quad 0\leq j\leq l_2-1,
\]
for all $r\in R_{u^2,p^m}$.

Denote
\begin{align}\label{eq:Rmodule}
   \mathcal{R}_{u^2,f_1,f_2}^{n_1,n_2}
=
\frac{R_{u^2,p^m}[x;\Theta]}{\left\langle f_1(x)^{j_1}\right\rangle}
\times
\frac{R_{u^2,p^m}[x;\Theta]}{\left\langle f_2(x)^{j_2}\right\rangle}=\mathcal{R}_{u^2,f_1}^{n_1}\times \mathcal{R}_{u^2,f_2}^{n_2},
\end{align}
where \(f_1(x)\) and \(f_2(x)\) are monic central polynomial in $R_{u^2,p^m}[x;\Theta]$ with
\(\deg(f_1(x))=l_1\), \(\deg(f_2(x))=l_2\), \(j_1,j_2\in\mathbb{N}\), $n_1=l_1j_1$, $n_2=l_2j_2.$ 

There is a bijection between
$R_{u^2,p^m}^{n_1}\times R_{u^2,p^m}^{n_2}$ and
$\mathcal{R}_{u^2,f_1,f_2}^{n_1,n_2}$ given by
\[
(c_0,\ldots,c_{{n_1}-1}\mid
c'_0,\ldots,c'_{{n_2}-1})
\longmapsto
(c(x)\mid c'(x)),
\]
where $c(x)=\sum_{i=0}^{{n_1}-1}c_i x^i,$ and $c'(x)=\sum_{j=0}^{{n_2}-1}c'_j x^j.$

For $h(x)\in R_{u^2,p^m}[x;\Theta]$ and
$(a(x)\mid b(x))\in
\mathcal{R}_{u^2,f_1,f_2}^{n_1,n_2}$, define
\[
h(x)\cdot(a(x)\mid b(x))
=
\bigl(
h(x)a(x)\bmod (f_1(x)^{j_1})
\mid
h(x)b(x)\bmod (f_2(x)^{j_2})
\bigr).
\]
Under the defined multiplication operation $\cdot$,
$\mathcal{R}_{u^2,f_1,f_2}^{n_1,n_2}$ is a left
$R_{u^2,p^m}[x;\Theta]$-module. It is easy to verify that, an $R_{u^2,p^m}$-linear code of length $n_1+n_2$ is double skew polycyclic codes if and only if its
polynomial representation is a left $R_{u^2,p^m}[x;\Theta]$-submodule of
$\mathcal{R}_{u^2,f_1,f_2}^{n_1,n_2}$.

In general, double skew polycyclic codes need not decompose as the direct product of two skew polycyclic codes. 
Let $\mathcal C_{f_1}$ and $\mathcal C_{f_2}$ be the projections of
$\mathcal C$ onto its first and second coordinate blocks, respectively:
\[
\mathcal C_{f_1}
=
\{c\in R_{u^2,p^m}^{n_1}:(c\mid d)\in\mathcal C
\text{ for some }d\in R_{u^2,p^m}^{n_2}\},
\]
and
\[
\mathcal C_{f_2}
=
\{d\in R_{u^2,p^m}^{n_2}:(c\mid d)\in\mathcal C
\text{ for some }c\in R_{u^2,p^m}^{n_1}\}.
\]
Then $\mathcal C_{f_1}$ and $\mathcal C_{f_2}$ are skew polycyclic
codes of lengths $n_1$ and $n_2$. The code $\mathcal C$ is called
separable if $\mathcal C=\mathcal C_{f_1}\times\mathcal{C}_{f_2}.$
Otherwise, it is called non-separable.

Let
\[
\mathbf{x}
=(x_0,\ldots,x_{\alpha-1}\mid x'_0,\ldots,x'_{\beta-1})
\quad\text{and}\quad
\mathbf{y}
=(y_0,\ldots,y_{\alpha-1}\mid y'_0,\ldots,y'_{\beta-1})
\]
be elements of $R_{u^2,p^m}^{l_1}\times R_{u^2,p^m}^{l_2}$. Their Euclidean inner
product is defined by
\[
\langle\mathbf{x},\mathbf{y}\rangle
=
\sum_{i=0}^{\alpha-1}x_i y_i
+
\sum_{j=0}^{\beta-1}x'_j y'_j.
\]
The Euclidean dual of an $R_{u^2,p^m}$-linear code
$\mathcal C\subseteq R_{u^2,p^m}^{l_1}\times R_{u^2,p^m}^{l_2}$ is
\[
\mathcal C^\perp
=
\left\{
\mathbf{x}\in R_{u^2,p^m}^{l_1}\times R_{u^2,p^m}^{l_2}:
\langle\mathbf{x},\mathbf{y}\rangle=0
\text{ for all }\mathbf{y}\in\mathcal C
\right\}.
\]

\subsection{Gray Map}Let $M$ be a nonsingular square matrix of order $2$
over $\mathbb{F}_{p^m}$. We define the Gray map from
$R_{u^2,p^m}$ to $\mathbb{F}_{p^m}^{2}$ by
$\phi(r)=(a_0,a_1)M$, where
$r=a_0+ua_1\in R_{u^2,p^m}$.
Clearly, $\phi$ is an $\mathbb{F}_{p^m}$-linear
bijection. This map can be extended component-wise to
\[
\Phi:R_{u^2,p^m}^{l_1}\times R_{u^2,p^m}^{l_2}
\longrightarrow
\mathbb{F}_{p^{m}}^{\,2l_1+2l_2},
\]
defined by

\begin{align} \label{eqation:gray}
\Phi(c_{0},\ldots,c_{l_1-1},d_{0},\ldots,d_{l_2-1})
=
(&\phi(c_{0}),\ldots,\phi(c_{l_1-1}),
\phi(d_{0}),\ldots,\phi(d_{l_2-1})),
\end{align}

where $c_i=a_{i,0}+ua_{i,1},$
$d_j=b_{j,0}+ub_{j,1},$
with \(a_{i,0},a_{i,1},b_{j,0},b_{j,1}\in\mathbb{F}_{p^{m}}\), and
$\phi(c_i)=\left(a_{i,1},\,a_{i,1}+a_{i,0}\right)M,$
$\phi(d_j)=\left(b_{j,1},\,b_{j,1}+b_{j,0}\right)M$ for all $1\leq i \leq \alpha-1,$ $1\leq j \leq \beta-1.$

\begin{lemma}
    The map $\Phi$ defined in Eq.
    \eqref{eqation:gray} is bijective and linear over $\mathbb{F}_{p^m}.$
\end{lemma}
The Gray weight of a vector $\mathbf{c}=(c_{0},c_{1},\ldots,c_{\alpha-1},d_{0},d_{1},\ldots,d_{\beta-1})
\in R_{2}^{\alpha}\times R_{2}^{\beta}$
is defined as the Hamming weight of its Gray image, that is,
\[
\operatorname{wt}_{G}(\mathbf{c})
=
\sum_{i=0}^{\alpha-1}\operatorname{wt}_{H}\bigl(\phi(c_i)\bigr)
+
\sum_{j=0}^{\beta-1}\operatorname{wt}_{H}\bigl(\phi(d_j)\bigr),
\]
where \(\operatorname{wt}_{H}\) denotes the Hamming weight over \(\mathbb{F}_{p^{m}}\). The Gray distance between two vectors \(\mathbf{c}\) and \(\mathbf{d}\) in \(R_{2}^{\alpha}\times R_{2}^{\beta}\) is defined by $d_{G}(\mathbf{c},\mathbf{d})
=
\operatorname{wt}_{G}(\mathbf{c}-\mathbf{d}).$ 

As an immediate consequence of the above discussion, we obtain the following result.

\begin{lemma}
Let \(\Phi\) be the Gray map defined above.
\begin{enumerate}
\item The map \(\Phi\) is an \(\mathbb{F}_{p^{m}}\)-linear distance preserving map from $R_{2}^{\alpha}\times R_{2}^{\beta}$(Gray distance)
to $\mathbb{F}_{p^{m}}^{\,2\alpha+2\beta}$ (Hamming  distance).

\item If \(\mathcal{C}\) is an double linear code of length \((\alpha,\beta)\) over \(R_{2}\) with Gray distance \(d_{G}\), then \(\Phi(\mathcal{C})\) is an $[2\alpha+2\beta, k^{'}, d_H]$ linear code over \(\mathbb{F}_{p^{m}}\).
\end{enumerate}
\end{lemma}

\section{ Structure of Double Skew Polycyclic Codes Over \texorpdfstring{$R_{u^2,p^m}$}{R2}}

\subsection{Generators} In this subsection, we first characterize all left \(R_{u^2,p^m}[x;\Theta]\)-submodule of 
$\mathcal{R}_{u^2,f_1,f_2}^{n_1,n_2}$ defined in \ref{eq:Rmodule}.
We also derive the necessary and sufficient condition for their separability. For each $i\in\{1,2\}$, define the surjective ring
homomorphism
\[
\mu:
\frac{R_{u^2,p^m}[x;\Theta]}
{\langle f_i(x)^{j_i}\rangle}
\longrightarrow
\frac{\mathbb{F}_{p^m}[x;\theta]}
{\langle\mu(f_i(x))^{j_i}\rangle}
=\mathcal{R}_{\mu(f_i)}^{n_i},
\qquad
g_0(x)+ug_1(x)\longmapsto g_0(x).
\]
For any left ideal $\mathcal{J}$ of
$\mathcal{R}_{u^2,f_i}^{n_i}$, define
$(\mathcal{J}:_{\mathcal{R}_{u^2,f_i}^{n_i}}u)
=
\left\{
h(x)\in\mathcal{R}_{u^2,f_i}^{n_i}
\mid uh(x)\in\mathcal{J}
\right\}.$
Since $\Theta(u)=u$, the image $\mu(\mathcal{J}:_{\mathcal{R}_{u^2,f_i}^{n_i}}u)$
is a left ideal of $\mathcal{R}_{\mu(f_i)}^{n_i}$.
The skew polycyclic code over $\mathbb{F}_{p^m}$
corresponding to this left ideal is called the
torsion code associated with $\mathcal{J}$ and
is denoted by $\operatorname{Tor}(\mathcal{J})$.
The annihilator of an element $r\in R_{u^2,p^m}$ is
defined by $\operatorname{Ann}(r)
=\{s\in R_{u^2,p^m}:sr=0\}.$
In particular, since $u^2=0$, we have $\operatorname{Ann}(u)
=\langle u\rangle=u\mathbb{F}_{p^m}.$
 Define
\[
\mathcal{B}_{\mu(f_i^{j_i})}
:=
\left\{
t_i(x)\in\mathbb{F}_{p^{m}}[x;\theta]
\,\middle|\,
t_i(x)\text{ is a monic  right divisor of }\mu(f_i(x)^{j_i})
\right\}
\] 
where  $\mu(f_i(x))$ is central polynomial in $\mathbb{F}_{p^{m}}[x;\theta]$.

The following result can be proved along the same lines as
\cite[Theorem 3.5]{HS23} and will be used to
establish the main result of this section.

\begin{theorem}[\cite{HS23}, Theorem 3.5]\label{thm:generalized}
Let $f(x)$ be a monic central polynomial of degree $l$
in $R_{u^2,p^m}[x;\Theta]$, where $\Theta(u)=u$.
Then every left $R_{u^2,p^m}[x;\Theta]$-submodule of $\mathcal{R}_{u^2,f}^{n}
=
\frac{R_{u^2,p^m}[x;\Theta]}
{\langle f(x)^j\rangle}$
is of the form
\[
\mathcal{I}=\langle( b_1(x)+ug(x)), (ub_2(x)) \rangle,
\]
where $n=jl,$ $b_1(x),b_2(x)\in\mathcal{B}_{\mu(f^j)}$,
$b_2(x)\mid_r b_1(x)$ and
$g(x)\in\mathcal{R}_{\mu(f)}^{n}$ with
$\deg(g(x))<\deg(b_2(x))$.
Moreover, the polynomial $g(x)$ is unique.
\end{theorem}
\begin{theorem}\label{thm:generator}
Every left $R_{u^2,p^m}[x;\Theta]$-submodule of $\mathcal{R}_{u^2,f_1,f_2}^{n_1,n_2}$ is of the form
\[
\begin{aligned}
\mathcal{I}=\langle
(b_1(x)+ug_1(x)\mid 0), (ub_2(x)\mid 0),
(\ell_1(x)\mid a_1(x)+ug_2(x)), (\ell_2(x)\mid ua_2(x))\rangle,
\end{aligned}
\]
where the following conditions are satisfied:
\begin{enumerate}
    \item $b_1(x), b_2(x)\in \mathcal{B}_{\mu(f_1^{j_1})}$, and
          $a_1(x), a_2(x)\in \mathcal{B}_{\mu(f_2^{j_2})}$.
    \item $\ell_1(x), \ell_2(x)\in \mathcal{R}_{u^2,f_1}^{n_1}$, $g_1(x)\in \mathcal{R}^{n_1}_{\mu(f_1)}$, and $g_2(x)\in \mathcal{R}^{n_2}_{\mu(f_2)}$.
    \item $b_2(x)\mid_r b_1(x)$ and $a_2(x)\mid_r a_1(x)$.
    \item $\deg g_1(x)<\deg b_2(x)$, and
          $\deg g_2(x)<\deg a_2(x)$.
    \item $\deg \ell_1(x),\,\deg \ell_2(x)<\deg b_1(x)$.
\end{enumerate}
\end{theorem}

\begin{proof}
Let $\mathcal{I}$ be a left $R_{u^2,p^m}[x;\Theta]$-submodule of $\mathcal{R}_{u^2,f_1,f_2}^{n_1,n_2}$. Consider a left \(R_{u^2,p^m}[x;\Theta]\)-module homomorphism $\phi:\mathcal{I}\longrightarrow \mathcal{R}_{u^2,f_2}^{n_2}$ defined by  
$\phi(f(x)\mid h(x))=h(x).$
Since $\phi(\mathcal{I})$ be a left $R_{u^2,p^m}[x;\Theta]$-submodule of $\mathcal{R}^{n_2}_{u^2,f_2}$, then by Theorem~\ref{thm:generalized}, we have $\phi(\mathcal{I})
=\langle a_1(x)+ug_2(x), ua_2(x)\rangle,$
where  $a_1(x),$ $a_2(x)\in \mathcal{B}_{\mu(f_2^{j_2})},$ $a_2(x)\mid_r a_1(x).$ Moreover, $g_2(x)\in \mathcal{R}^{n_2}_{\mu(f_2)}$, and if $a_2(x)\neq0$ then $\deg g_2(x)<\deg a_2(x).$
Hence there exists an element $r_1(x),$ $ R_{u^2,p^m}(x) \in \mathcal{R}_{u^2,f_1}^{n_1}$ such that $\phi(r_1(x) \mid a_1(x)+ug_2(x))=a_1(x)+ug_2(x),$ and $\phi(R_{u^2,p^m}(x) \mid ua_2(x))=ua_2(x).$ 

Observe that $\ker (\phi)=\{ (p(x)\mid0)\in \mathcal{I} : p(x)\in \mathcal{R}_{u^2,f_1}^{n_1}\}.$
Define $J=\{\,h(x)\in \mathcal{R}^{n_1}_{2,f_1}\mid (h(x)\mid 0)\in \mathcal{I}\,\}.$
Clearly, \(J\) is a left submodule of
\(\mathcal{R}^{n_1}_{u^2,f_1}\).
Hence, by Theorem~\ref{thm:generalized}, we have $J=
\langle b_1(x)+ug_1(x), ub_2(x)\rangle,$
where $b_1(x), b_2(x) \in \mathcal{B}_{\mu(f_1^{j_1})},$ $b_2(x)\mid_r b_1(x).$  Also, $g_1(x)\in \mathcal{R}^{n_1}_{\mu(f_1)}$ and if $b_2(x)\neq0$ then $\deg g_1(x)<\deg b_2(x).$ For any element $(h(x)\mid 0) \in \ker(\phi),$ we have $h(x) \in J=\langle b_1(x)+ug_1(x),
ub_2(x)\rangle$, then there exist $h_1(x), h_2(x) \in \mathcal{R}^{n_1}_{u^2,f_1}$ such that $h(x)=h_1(x)\cdot(b_1(x)+ug_1(x))+h_2(x)\cdot(ub_2(x)).$
Hence 
\[
(h(x)\mid 0)=h_1(x)\cdot ((b_1(x)+ug_1(x))\mid 0)+h_2(x)\cdot(ub_2(x)\mid 0).
\]This implies $\ker\phi$ is generated by $\langle b_1(x)+ug_1(x)\mid 0), (ub_2(x)\mid 0)\rangle.$ Then, $\mathcal{I}$ can be generated as a left $R_{u^2,p^m}[x;\Theta]$-submodule of $\mathcal{R}_{u^2,f_1,f_2}^{n_1,n_2}$ by the elements of the form  $(b_1(x)+ug_1(x)\mid 0),$ $(ub_2(x)\mid0),$ $(\ell_1(x)\mid a_1(x)+ua_2(x))$, and $(\ell_2(x)\mid ua_2(x)).$ Thus, any element in $\mathcal{I}$ can be expressed as \[f_1(x)\cdot(b_1(x)+ug_1(x)\mid 0)
+
f_2(x)\cdot(ub_2(x)\mid0)
+
f_3(x)\cdot(\ell_1(x)\mid a_1(x)+ua_2(x))
+
f_4(x)\cdot(\ell_2(x)\mid ua_2(x)),\] where $f_i(x) \in R_{u^2,p^m}[x;\Theta]$ for $i=1,2,3,4.$
Consequently,
\[
\begin{aligned}
\mathcal{I}
=
\langle
(b_1(x)+ug_1(x)\mid 0), (ub_2(x)\mid 0), (r_1(x)\mid a_1(x)+ug_2(x)), 
(R_{u^2,p^m}(x)\mid ua_2(x))\rangle.
\end{aligned}
\]
Using the right division algorithm, $r_1(x)
=
q_1(x)(b_1(x)+ug_1(x))
+\ell_1(x),$ where  $\deg \ell_1(x)<\deg b_1(x).$
Hence
\begin{align*}
    (\ell_1(x)\mid a_1(x)+ug_2(x))=(r_1(x)\mid a_1(x)+ua_2(x))-q_1(x)(b_1(x)+ug_1(x)\mid 0)
\in \mathcal{I}.
\end{align*} Similarly, $\deg\ell_2(x)<\deg b_1(x).$ 
\end{proof}

 Let $\mathcal{I}_{f_1}$ and $\mathcal{I}_{f_2}$ denote the
projections of $\mathcal{I}$ onto
$\mathcal{R}_{u^2,f_1}^{n_1}$ and
$\mathcal{R}_{u^2,f_2}^{n_2}$, respectively. Clearly,
$\mathcal{I}_{f_1}$ and $\mathcal{I}_{f_2}$ are left
$R_{u^2,p^m}[x;\Theta]$-submodules of $\mathcal{R}_{2,f_1}^{n_1}$ and
$\mathcal{R}_{2,f_2}^{n_2}$. For our convenience, let $F_1(x)=b_1(x)+ug_1(x),$ $F_2(x)=a_1(x)+ug_2(x).$ 

The following lemma describes the generator structure
of the projections of a double skew polycyclic code.

\begin{lemma}\label{lemm:projection}
Let $\mathcal{I}$ be a double skew polycyclic code as given in Theorem~\ref{thm:generator}. Then
\[
\begin{aligned}
\mathcal{I}_{f_1}
=\langle F_1(x),ub_2(x),\ell_1(x),\ell_2(x)\rangle,\quad
\mathcal{I}_{f_2}=\langle F_2(x),ua_2(x)\rangle,
\end{aligned}
\]

\end{lemma}

The following theorem characterizes double separable skew polycyclic codes over $R_{u^2,p^m}$.
\begin{theorem}\label{thm:separable}
Let $\mathcal{I}=\langle
(b_1(x)+ug_1(x)\mid 0), (ub_2(x)\mid 0),
(\ell_1(x)\mid a_1(x)+ug_2(x)), (\ell_2(x)\mid ua_2(x))\rangle,$ be a double skew polycyclic code. Then the following conditions are equivalent:
\begin{enumerate}
    \item $\mathcal{I}$ is a separable code;

    \item $\ell_1(x),\ell_2(x)\in \langle F_1(x), ub_2(x)\rangle$;

    \item $\mathcal{I}_{f_1}=\langle F_1(x), ub_2(x)\rangle$ and
    $\mathcal{I}_{f_2}=\langle F_2(x), ua_2(x)\rangle$;

    \item $\mathcal{I}
    =\langle
    (F_1(x)\mid 0), (ub_2(x)\mid 0), (0\mid F_2(x)), (0\mid ua_2(x))\rangle.$
    \end{enumerate}
\end{theorem}

\begin{proof}
\noindent
\text{(1) $\Rightarrow$ (2).}
Assume that $\mathcal{I}$ is separable.
Since $(\ell_1(x)\mid F_2(x)),$
$(\ell_2(x)\mid ua_2(x))\in\mathcal{I},$
we have $\ell_1(x),\ell_2(x)\in\mathcal{I}_{f_1}$.
Moreover, $0\in\mathcal{I}_{f_2}$.
Hence, by separability,
$(\ell_1(x)\mid 0),\,
(\ell_2(x)\mid 0)\in\mathcal{I}.$
By Theorem~\ref{thm:generator}, we have
\[
\begin{aligned}
(\ell_1(x)\mid 0),\,
(\ell_2(x)\mid 0)
\in\ker\phi
={}&\langle
(F_1(x)\mid 0), (ub_2(x)\mid 0)\rangle.
\end{aligned}
\]
Then there exist polynomials
$p_1(x),p_2(x),q_1(x),q_2(x)
\in R_{u^2,p^m}[x;\Theta]$ such that
\[
\ell_1(x)
=p_1(x)F_1(x)+p_2(x)ub_2(x), \quad \ell_2(x)
=q_1(x)F_1(x)+q_2(x)ub_2(x)
\]
in $\mathcal{R}_{u^2,f_1}^{n_1}$.
Consequently, $\ell_1(x),\ell_2(x)\in \langle F_1(x), ub_2(x)\rangle .$

\medskip
\noindent
\text{(2) $\Rightarrow$ (4).}
Suppose that $\ell_1(x),\ell_2(x)\in \langle F_1(x), ub_2(x)\rangle$.
Then there exist polynomials
$p_1(x),$ $p_2(x),$ $q_1(x),$ $q_2(x)
\in R_{u^2,p^m}[x;\Theta]$ such that
\[
\begin{aligned}
\ell_1(x)
=p_1(x)F_1(x)+p_2(x)ub_2(x),\quad 
\ell_2(x)
=q_1(x)F_1(x)+q_2(x)ub_2(x)
\end{aligned}
\]
in $\mathcal{R}_{u^2,f_1}^{n_1}$.
Thus, $(\ell_1(x)\mid 0),\,
(\ell_2(x)\mid 0)
\in\ker\phi\subseteq\mathcal{I}.$
It follows that
\[
\begin{aligned}
(\ell_1(x)\mid F_2(x))-(\ell_1(x)\mid 0)
&=(0\mid F_2(x))\in\mathcal{I},\\
(\ell_2(x)\mid ua_2(x))-(\ell_2(x)\mid 0)
&=(0\mid ua_2(x))\in\mathcal{I}.
\end{aligned}
\]
Also, we have
\[
\begin{aligned}
(\ell_1(x)\mid F_2(x))
=(\ell_1(x)\mid 0)+(0\mid F_2(x)),\quad
(\ell_2(x)\mid ua_2(x))
=(\ell_2(x)\mid 0)+(0\mid ua_2(x)).
\end{aligned}
\]
Since $(\ell_1(x)\mid 0)$ and $(\ell_2(x)\mid 0)$
are generated by $(F_1(x)\mid 0)$ and
$(ub_2(x)\mid 0)$, the two generating sets
generate the same code, and condition {\rm(4)}
follows.

\medskip
\noindent
\text{(4) $\Rightarrow$ (1).}
Let $\mathcal{I}=\langle
(F_1(x)\mid 0), (ub_2(x)\mid 0), (0\mid F_2(x)), (0\mid ua_2(x))\rangle.$
Then $\mathcal{I}
=\mathcal{I}_{f_1}\times\mathcal{I}_{f_2},$
which shows that $\mathcal{I}$ is a separable code.

\medskip
\noindent
\text{(2) $\Leftrightarrow$ (3).}
By Theorem~\ref{thm:generator}, we have
$\mathcal{I}_{f_1}
=\langle F_1(x), ub_2(x), \ell_1(x), \ell_2(x)\rangle$
and $\mathcal{I}_{f_2}
=\langle F_2(x), ua_2(x)\rangle.$
If $\ell_1(x),\ell_2(x)\in \langle F_1(x), ub_2(x)\rangle$, then
$\mathcal{I}_{f_1}\subseteq \langle F_1(x), ub_2(x)\rangle$.
Also, $\langle F_1(x), ub_2(x)\rangle\subseteq\mathcal{I}_{f_1}$.
Therefore, $\mathcal{I}_{f_1}=\langle F_1(x), ub_2(x)\rangle.$
Conversely, suppose that
$\mathcal{I}_{f_1}=\langle F_1(x), ub_2(x)\rangle$ and
$\mathcal{I}_{f_2}=\langle F_2(x), ua_2(x)\rangle$.
Since $\ell_1(x),\ell_2(x)\in\mathcal{I}_{f_1}$,
it follows that
$\ell_1(x),\ell_2(x)\in \langle F_1(x), ub_2(x)\rangle$.
\end{proof}

The following example illustrates that a double skew
polycyclic code need not be separable and demonstrates
the conditions established in Theorem~\ref{thm:separable}.
\begin{example}
Let $R_{u^2,2^2}=\mathbb{F}_4+u\mathbb{F}_4$, where
$u^2=0$ and $\mathbb{F}_4=\mathbb{F}_2(\omega)$ with
$\omega^2+\omega+1=0$. Consider the automorphism
$\Theta(a+ub)=a^2+ub^2$. Clearly, $o(\Theta)=2$.
Let $l_1=l_2=4$, $j_1=j_2=1$, and
$f_1(x)=f_2(x)=x^4+x^2+1.$
Consider the double skew polycyclic code
\[
\mathcal{I}=
\langle
(x^2+x+1\mid 0),(u\mid 0),
(1\mid x^2+x+1),(0\mid u)
\rangle.
\]
Here, $F_1(x)=F_2(x)=x^2+x+1$,
$b_2(x)=a_2(x)=1$, $\ell_1(x)=1$, and $\ell_2(x)=0$.

Let $h(x)=x^2+x+1$. Since $f_1(x)=f_2(x)=h(x)^2$,
the kernel of the projection onto the second component
is given by
$\ker(\phi)=\langle(h(x)\mid 0),(u\mid 0)\rangle.$
Clearly, $\ell_1(x)=1\notin\langle F_1(x),ub_2(x)\rangle
=\langle x^2+x+1,u\rangle.$
Therefore, by Theorem~\ref{thm:separable},
$\mathcal{I}$ is non-separable.
Moreover, by Lemma~\ref{lemm:projection}, we have
\[
\begin{aligned}
\mathcal{I}_{f_1}
=\langle x^2+x+1,u,1\rangle
=\mathcal{R}_{u^2,f_1}^{4},\quad
\mathcal{I}_{f_2}
=\langle x^2+x+1,u\rangle.
\end{aligned}
\]
Since $(1\mid 0)\in\mathcal{I}_{f_1}\times
\mathcal{I}_{f_2}$ but $(1\mid 0)\notin \mathcal{I}$,
we obtain $\mathcal{I}\neq
\mathcal{I}_{f_1}\times\mathcal{I}_{f_2}.$
Hence, $\mathcal{I}$ is a non-separable double skew
polycyclic code.
\end{example}

\subsection{Generating Sets of Double Skew Polycyclic Codes over \texorpdfstring{$R_{u^2,p^m}$}{R2}}

A minimal generating set of a double skew polycyclic code
$\mathcal{I}$ over $R_{u^2,p^m}$ is a set of codewords
that generates $\mathcal{I}$ as an $R_{u^2,p^m}$-module
and has no proper subset that generates $\mathcal{I}$.

The following theorem determines a minimal generating
set of a double skew polycyclic code over $R_{u^2,p^m}$.
\begin{theorem}\label{thm:mgs}
Let $\mathcal{I}=\langle
(b_1(x)+ug_1(x)\mid0),(ub_2(x)\mid0),
(\ell_1(x)\mid a_1(x)+ug_2(x)),
(\ell_2(x)\mid ua_2(x))\rangle$
be a double skew polycyclic code over $R_{u^2,p^m}$
with generators chosen as in
Theorem~\ref{thm:generator}, where
$\deg b_1(x)=\alpha_1$, $\deg b_2(x)=\alpha_2$,
$\deg a_1(x)=\beta_1$, and $\deg a_2(x)=\beta_2$.
Let $b_0(x)=\gcd_r(b_1(x),\mu(\ell_2(x))),$ $\deg b_0(x)=\gamma.$
Define
\[
\begin{aligned}
S_1&=\{x^i(b_1(x)+ug_1(x)\mid0)
\mid0\le i\le l_1j_1-\alpha_1-1\},\\
S_2&=\{x^i(ub_2(x)\mid0)
\mid0\le i\le\gamma-\alpha_2-1\},\\
S_3&=\{x^i(\ell_1(x)\mid a_1(x)+ug_2(x))
\mid0\le i\le l_2j_2-\beta_1-1\},\\
S_4&=\{x^i(\ell_2(x)\mid ua_2(x))
\mid0\le i\le\beta_1-\beta_2-1\}.
\end{aligned}
\]
Then $S=S_1\cup S_2\cup S_3\cup S_4$ forms a
minimal generating set of $\mathcal{I}$ as an
$R_{u^2,p^m}$-module. Moreover,
$|S|=l_1j_1+l_2j_2-\alpha_1-\alpha_2-\beta_2+\gamma.$
\end{theorem}

\begin{proof}

Let $\phi$ be the $R_{u^2,p^m}[x;\Theta]$-module
homomorphism defined in Theorem~\ref{thm:generator}.
Then
\[
\ker\phi=\langle(b_1(x)+ug_1(x)\mid0),
(ub_2(x)\mid0)\rangle.
\] Observe that 
$\mathcal{I}_{f_2}\cap u\mathcal{R}_{u^2,f_2}^{n_2}
=u\mu^{-1}(
\mu(\mathcal{I}_{f_2}:
_{\mathcal{R}_{u^2,f_2}^{n_2}}u))=u\mu^{-1}(\langle a_2(x)\rangle)=\langle ua_2(x)\rangle,$  and \linebreak $\phi^{-1}(\langle ua_2(x)\rangle)
=\ker\phi+\langle(\ell_2(x)\mid ua_2(x))\rangle.$
Since $\phi$ is a module homomorphism and
$\operatorname{Ann}(u)=\langle u\rangle$, for any
$c(x)\in\mathcal{I}$, we have
\[
\begin{aligned}
uc(x)\in\ker\phi
&\iff u\phi(c(x))=0\\
&\iff \phi(c(x))\in
\mathcal{I}_{f_2}\cap u\mathcal{R}_{u^2,f_2}^{n_2}\\
&\iff \phi(c(x))\in\langle ua_2(x)\rangle.
\end{aligned}
\]
Consequently, $u\mathcal{I}\cap\ker\phi
=u\phi^{-1}(\langle ua_2(x)\rangle)$.
Therefore, \begin{align*}
u\mathcal{I}\cap\ker\phi
&=u\phi^{-1}(\langle ua_2(x)\rangle)\\
&=u(\ker\phi)+\langle(u\ell_2(x)\mid0)\rangle\\
&=\langle(ub_1(x)\mid0),
(u\mu(\ell_2(x))\mid0)\rangle\\
&=\langle(ub_0(x)\mid0)\rangle,
\end{align*}
where $b_0(x)=\gcd_r(b_1(x),\mu(\ell_2(x)))$. Moreover, since
$u(\ell_2(x)\mid ua_2(x))
=(u\mu(\ell_2(x))\mid0)
\in\ker\phi\cap
(u\mathcal{R}_{u^2,f_1}^{n_1}\times\{0\})
=\langle(ub_2(x)\mid0)\rangle,$
there exists $h(x)\in\mathbb{F}_{p^m}[x;\theta]$
such that $\mu(\ell_2(x))\equiv h(x)b_2(x)
\pmod{\mu(f_1(x)^{j_1})}.$
Since $b_2(x)\mid_r\mu(f_1(x)^{j_1})$, it follows
that $b_2(x)\mid_r\mu(\ell_2(x))$.
 Also, $b_2(x)\mid_r b_1(x)$, this implies
$b_2(x)\mid_r b_0(x)\mid_r b_1(x).$
Hence, $\alpha_2\leq\gamma\leq\alpha_1$.

Let $c(x)\in\mathcal{I}$. By
Theorem~\ref{thm:generator}, there exist
$h_i(x)\in R_{u^2,p^m}[x;\Theta]$,
$i=1,2,3,4$, such that
\begin{align*}
c(x)=&h_1(x)\cdot(b_1(x)+ug_1(x)\mid0)
+h_2(x)\cdot(ub_2(x)\mid0)\\&
+h_3(x)\cdot(\ell_1(x)\mid a_1(x)+ug_2(x))
+h_4(x)\cdot(\ell_2(x)\mid ua_2(x)).
\end{align*}
\noindent\textbf{Case I:}
Consider $h_1(x)\cdot(b_1(x)+ug_1(x)\mid0)$.
Since $b_1(x)\mid_r\mu(f_1(x)^{j_1})$, write
$\mu(f_1(x)^{j_1})=p_1(x)b_1(x)$.
By the right division algorithm,
\[
h_1(x)=q_1(x)p_1(x)+r_1(x),
\qquad \deg r_1(x)<l_1j_1-\alpha_1.
\]
Since $p_1(x)(b_1(x)+ug_1(x)\mid0)\in\ker\phi$
and
$\mu(p_1(x)(b_1(x)+ug_1(x)))=0$
in $\mathcal{R}_{1,\mu(f_1)}^{n_1}$, we have
\[
p_1(x)\cdot(b_1(x)+ug_1(x)\mid0)\in\ker\phi\cap
\left(u\mathcal{R}_{u^2,f_1}^{n_1}\times\{0\}\right)=\langle(ub_2(x)\mid0)\rangle.
\]
Consequently,
\[
h_1(x)\cdot(b_1(x)+ug_1(x)\mid0)
\in\operatorname{Span}(S_1)
+\langle(ub_2(x)\mid0)\rangle.
\]
It remains to show that $\langle(ub_2(x)\mid0)\rangle
\subseteq\operatorname{Span}(S_2)+u\mathcal{I}.$

\noindent\textbf{Case II:}
Consider $h_2(x)\cdot(ub_2(x)\mid0)$.
Since $b_2(x)\mid_r b_0(x)$, write
$b_0(x)=p_2(x)b_2(x)$. By the right division algorithm,
\[
h_2(x)=q_2(x)p_2(x)+r_2(x),
\qquad \deg r_2(x)<\gamma-\alpha_2.
\]
Since $(ub_0(x)\mid0)\in u\mathcal{I}$, we obtain
\begin{align*}
h_2(x)\cdot(ub_2(x)\mid0)
&=q_2(x)(ub_0(x)\mid0)
+r_2(x)(ub_2(x)\mid0)\\
&\equiv r_2(x)(ub_2(x)\mid0)
\pmod{u\mathcal{I}}.
\end{align*}Since $\deg r_2(x)<\gamma-\alpha_2$, we have
$r_2(x)(ub_2(x)\mid0)\in\operatorname{Span}(S_2)$.
Consequently,
\[
\langle(ub_2(x)\mid0)\rangle
\subseteq\operatorname{Span}(S_2)+u\mathcal{I}.
\]
Thus, by Cases~I, we obtain $\ker\phi\subseteq
\operatorname{Span}(S_1\cup S_2)+u\mathcal{I}.$

\noindent\textbf{Case III:}
Consider $h_3(x)\cdot(\ell_1(x)\mid a_1(x)+ug_2(x))$.
Since $a_1(x)\mid_r\mu(f_2(x)^{j_2})$, write
$\mu(f_2(x)^{j_2})=p_3(x)a_1(x)$.
By the right division algorithm,
\[
h_3(x)=q_3(x)p_3(x)+r_3(x),
\qquad \deg r_3(x)<l_2j_2-\beta_1.
\]
Since
$\mu(p_3(x)(a_1(x)+ug_2(x)))=0$
in $\mathcal{R}_{1,\mu(f_2)}^{n_2}$, we have
\[
p_3(x)(a_1(x)+ug_2(x))
\in\mathcal{I}_{f_2}\cap
u\mathcal{R}_{u^2,f_2}^{n_2}
=\langle ua_2(x)\rangle.
\]
Thus, there exists
$t(x)\in\mathbb{F}_{p^m}[x;\theta]$ such that $p_3(x)(\ell_1(x)\mid a_1(x)+ug_2(x))
-t(x)(\ell_2(x)\mid ua_2(x))\in\ker\phi.$
Since $\deg r_3(x)<l_2j_2-\beta_1$, we obtain
\begin{align*}
&h_3(x)\cdot(\ell_1(x)\mid a_1(x)+ug_2(x))\\
&\quad\in\operatorname{Span}(S_3)+\ker\phi
+\langle(\ell_2(x)\mid ua_2(x))\rangle\\
&\quad\subseteq
\operatorname{Span}(S_1\cup S_2\cup S_3)
+\langle(\ell_2(x)\mid ua_2(x))\rangle
+u\mathcal{I},
\end{align*}
where the last inclusion follows from Cases~I and II.
It remains to show that $\langle(\ell_2(x)\mid ua_2(x))\rangle
\subseteq\operatorname{Span}(S_1\cup S_2\cup S_4)
+u\mathcal{I}.$

\noindent\textbf{Case IV:}
Consider $h_4(x)\cdot(\ell_2(x)\mid ua_2(x))$.
Since $a_2(x)\mid_r a_1(x)$, write
$a_1(x)=p_4(x)a_2(x)$.
By the right division algorithm,
\[
h_4(x)=q_4(x)p_4(x)+r_4(x),
\qquad \deg r_4(x)<\beta_1-\beta_2.
\]
Since $u^2=0$ and $\Theta(u)=u$, we have
\begin{align*}
p_4(x)\cdot(\ell_2(x)\mid ua_2(x))
={}&u(\ell_1(x)\mid a_1(x)+ug_2(x))+(p_4(x)\ell_2(x)-u\ell_1(x)\mid0),
\end{align*}
where $(p_4(x)\ell_2(x)-u\ell_1(x)\mid0)
\in\ker\phi$. Consequently, $p_4(x)\cdot(\ell_2(x)\mid ua_2(x))
\in u\mathcal{I}+\ker\phi.$
Since $\deg r_4(x)<\beta_1-\beta_2$, we obtain
\begin{align*}
h_4(x)\cdot(\ell_2(x)\mid ua_2(x))
\in\operatorname{Span}(S_4)+\ker\phi+u\mathcal{I} \subseteq\operatorname{Span}(S_1\cup S_2\cup S_4)
+u\mathcal{I}.
\end{align*}
Therefore, by Cases~I--IV, we obtain
$\mathcal{I}=\operatorname{Span}(S)+u\mathcal{I}.$
Multiplying both sides by $u$ and using $u^2=0$,
we have $u\mathcal{I}=u\operatorname{Span}(S)
\subseteq\operatorname{Span}(S).$
Hence, $\mathcal{I}=\operatorname{Span}(S)$.
Thus, $S$ generates $\mathcal{I}$ as an
$R_{u^2,p^m}$-module.
For minimality of $S$,
suppose that
\begin{align*}
&e_1(x)\cdot(b_1(x)+ug_1(x)\mid0)
+e_2(x)\cdot(ub_2(x)\mid0)\\
&\quad+e_3(x)\cdot(\ell_1(x)\mid a_1(x)+ug_2(x))
+e_4(x)\cdot(\ell_2(x)\mid ua_2(x))
\in u\mathcal{I},
\end{align*}
where $e_i(x)\in\mathbb{F}_{p^m}[x;\theta]$ with
\[
\begin{aligned}
\deg e_1(x)&<l_1j_1-\alpha_1,&
\deg e_2(x)&<\gamma-\alpha_2,\\
\deg e_3(x)&<l_2j_2-\beta_1,&
\deg e_4(x)&<\beta_1-\beta_2.
\end{aligned}
\]
Considering the second component modulo $u$, we obtain
$e_3(x)a_1(x)\equiv0
\pmod{\mu(f_2(x)^{j_2})}.$
Since, $\deg e_3(x)<l_2j_2-\beta_1,$ we have $e_3(x)=0$.
Thus, the images of the elements of $S$ form a basis
of $\mathcal{I}/u\mathcal{I}$ over $\mathbb{F}_{p^m}$.
Since $R_{u^2,p^m}$ is a finite local ring with
unique maximal ideal $\langle u\rangle$, by
Nakayama's lemma \cite[Theorem~2.3]{Matsumura1989},
$S$ is a minimal generating set of $\mathcal{I}$
as an $R_{u^2,p^m}$-module. Finally,
\begin{align*}
|S|
&=|S_1|+|S_2|+|S_3|+|S_4|\\
&=l_1j_1+l_2j_2-\alpha_1-\alpha_2-\beta_2+\gamma.
\end{align*}
\end{proof}

All computations in the examples are performed using
the MAGMA computational algebra system~\cite{bosma1997magma}.
The optimality of the constructed Gray images is verified
using Grassl's database~\cite{grassl2008bounds}.

\begin{example}
Let $R_{u^2,7^7}=\mathbb{F}_{7^7}+u\mathbb{F}_{7^7}$,
where $u^2=0$, and let $w$ be a primitive element of
$\mathbb{F}_{7^7}$ satisfying $w^7=w+3$.
Let $\theta$ be the Frobenius automorphism of
$\mathbb{F}_{7^7}$ defined by $\theta(a)=a^7$.
Extend $\theta$ to $R_{u^2,7^7}$ by
$\Theta(a+ub)=\theta(a)+u\theta(b)$.
Take $f_1(x)=f_2(x)=x^7-2$ and $j_1=j_2=1$.
Since $o(\Theta)=7$, by Proposition~\ref{prop:central},
$x^7-2$ is a central polynomial in
$R_{u^2,7^7}[x;\Theta]$. Put
\[
\mathcal{R}^{7,7}_{u^2,2,2}
=
\frac{R_{u^2,7^7}[x;\Theta]}{\langle x^7-2\rangle}
\times
\frac{R_{u^2,7^7}[x;\Theta]}{\langle x^7-2\rangle}.
\]

\medskip
\noindent\textup{(i)}
The linear factors appearing in the following monic
right divisor of $x^7-2$ are obtained using
SageMath~\cite{SageMath},
\[
\begin{aligned}
b_1(x)
={}&(x+5w^5+6w^3+2w^2+2w+2)\\
&\cdot(x+2w^6+4w^5+3w^4+5w^3+3w^2+3w+1)\\
&\cdot(x+2w^6+6w^5+4w^4+4w^3+w^2+2w+3)\\
&\cdot(x+6w^5+6w^4+5w^3+2w^2+5w+6).
\end{aligned}
\]
Take $a_1(x)=1$, $\ell_1(x)=1+2x+x^2+x^3$, and let
$\mathcal{I}_1=
\langle(b_1(x)\mid0),(\ell_1(x)\mid a_1(x))\rangle.$
Choose $b_2(x)=b_1(x)$, $a_2(x)=a_1(x)$,
$g_1(x)=g_2(x)=0$, and $\ell_2(x)=u\ell_1(x)$.
Since $\mu(\ell_2(x))=0$, we have
$b_0(x)=\gcd_r(b_1(x),\mu(\ell_2(x)))=b_1(x).$
Thus, $\gamma=\alpha_1=\alpha_2=4$ and
$\beta_1=\beta_2=0$.
By Theorem~\ref{thm:mgs}, a minimal generating set
of $\mathcal{I}_1$ as an $R_{u^2,7^7}$-module is
\[
\begin{aligned}
S_1=\{x^i(b_1(x)\mid0):0\leq i\leq2\}\cup\{x^i(\ell_1(x)\mid a_1(x)):0\leq i\leq6\}.
\end{aligned}
\]

\medskip
\noindent\textup{(ii)}
Take
\[
\begin{aligned}
b_1(x)&=(x-2)^7=x^7-2,\\
a_1(x)&=x+2w^6+6w^5+4w^4+4w^3+w^2+2w+3,\\
\ell_1(x)&=(x+2w^6+6w^5+4w^4+4w^3+w^2+2w+3)^5\\
&\quad\cdot(x+6w^5+6w^4+5w^3+2w^2+5w+6).
\end{aligned}
\]
Let $\mathcal{I}_2=\langle(\ell_1(x)\mid a_1(x))\rangle.$
Choose $b_2(x)=b_1(x)$, $a_2(x)=a_1(x)$,
$g_1(x)=g_2(x)=0$, and $\ell_2(x)=u\ell_1(x)$.
As in (i), we have $b_0(x)=b_1(x)$.
Thus, $\gamma=\alpha_1=\alpha_2=7$ and
$\beta_1=\beta_2=1$.
By Theorem~\ref{thm:mgs}, a minimal generating set
of $\mathcal{I}_2$ as an $R_{u^2,7^7}$-module is
\[
S_2=\{x^i(\ell_1(x)\mid a_1(x)):0\leq i\leq5\}.
\]
Both $\mathcal{I}_1$ and $\mathcal{I}_2$ are
$R_{u^2,7^7}$-modules having parameters $[14,10,5]$
and $[14,6,7]$, respectively.
\end{example}
\begin{example}
Let $R_{u^2,p^m}=\mathbb{F}_{p^m}+u\mathbb{F}_{p^m}$,
where $u^2=0$.
Consider the double skew polycyclic code described in
Theorem~\ref{thm:generator}.

For $p=2$ and $m=2$, let
$\mathbb{F}_4=\mathbb{F}_2(\omega)$, where
$\omega^2+\omega+1=0$, and define
$\Theta(a+ub)=a^2+ub^2$. Then $o(\Theta)=2$.

For $p=3$ and $m=2$, let
$\mathbb{F}_9=\mathbb{F}_3(\omega)$, where
$\omega^2+1=0$, and define
$\Theta(a+ub)=a^3+ub^3$. Then $o(\Theta)=2$.

For $p=3$ and $m=3$, let
$\mathbb{F}_{27}=\mathbb{F}_3(\omega)$, where
$\omega^3=\omega+1$, and define
$\Theta(a+ub)=a^3+ub^3$. Then $o(\Theta)=3$.

For $p=2$ and $m=6$, let
$\mathbb{F}_{64}=\mathbb{F}_2(\omega)$, where
$\omega^6+\omega+1=0$, and define
$\Theta(a+ub)=a^2+ub^2$. Then $o(\Theta)=6$.

Since the defining polynomials $f_1(x)$ and $f_2(x)$
listed in Table~\ref{tab:optimal-gray-images} are of
the form $x^{l_1}-1$ and $x^{l_2}-1$, respectively,
and $o(\Theta)\mid\gcd(l_1,l_2)$ in each case,
they are central in $R_{u^2,p^m}[x;\Theta]$ by
Proposition~\ref{prop:central}. For all the codes listed in this table, we take $M=\begin{pmatrix}
0&1\\
1&1
\end{pmatrix}$
in the definition of the Gray map.
Using the generator structure established in
Theorem~\ref{thm:generator} and the Gray map defined in
\eqref{eqation:gray}, we obtain some double skew
polycyclic codes whose Gray images are optimal linear
codes, as listed in Table~\ref{tab:optimal-gray-images}.

\begin{sidewaystable}[htbp]
\centering
\renewcommand{\arraystretch}{2}
\setcellgapes{5pt}
\makegapedcells
\caption{Optimal Gray images of
$R_{u^2,p^m}$-double skew polycyclic codes.}
\label{tab:optimal-gray-images}

\begin{tabular}{|c|c|c|c|c|c|c|c|c|c|c|c|}
\hline
\(p^m\)
& \(f_1(x)\)
& \(f_2(x)\)
& \(b_1(x)\)
& \(b_2(x)\)
& \(a_1(x)\)
& \(a_2(x)\)
& \(g_1(x)\)
& \(g_2(x)\)
& \(\ell_1(x)\)
& \(\ell_2(x)\)
& \(\Phi(\mathcal{C})\)
\\
\hline

\(4\)
& \(x^4-1\)
& \(x^2-1\)
& \(1+x+x^2+x^3\)
& \(1+x\)
& \(1+x\)
& \(1+x\)
& \(1\)
& \(\omega\)
& \makecell{\((1+u\omega)+ux\)\\
             \(+(1+u\omega)x^2\)}
& \makecell{\(u\omega+ux\)\\
             \(+u\omega^2x^2\)}
& \([12,7,4]_4\)
\\
\hline

\(4\)
& \(x^6-1\)
& \(x^2-1\)
& \makecell{\(\omega^2+\omega x+x^2+\)\\
             \(\omega^2x^3+\omega x^4+x^5\)}
& \makecell{\(\omega+x+\omega x^2\)\\
             \(+x^3\)}
& \(1+x\)
& \(1+x\)
& \makecell{\(\omega^2+\omega^2x\)\\
             \(+x^2\)}
& \(\omega\)
& \makecell{\((\omega^2+u\omega)+\omega^2x\)\\
             \(+(\omega^2+u)x^2\)\\
             \(+u\omega^2x^3\)}
& \makecell{\((\omega+u)+x\)\\
             \(+(\omega+u\omega)x^2\)\\
             \(+u\omega x^3+\omega^2x^4\)}
& \([16,11,4]_4\)
\\
\hline

\(9\)
& \(x^2-1\)
& \(x^4-1\)
& \(x+2\)
& \(x+2\)
& \(x+1\)
& \(x+1\)
& \(2+2\omega\)
& \(2+\omega\)
& \(2+2u\)
& \(u(2+\omega)\)
& \([12,10,2]_9\)
\\
\hline

\(9\)
& \(x^4-1\)
& \(x^4-1\)
& \(x+2\)
& \(x+2\)
& \(x^2+1\)
& \(x^2+1\)
& \(1+\omega\)
& \(2+\omega x\)
& \(1+u\omega\)
& \(\omega+u(1+\omega)\)
& \([16,13,3]_9\)
\\
\hline

\(27\)
& \(x^3-1\)
& \(x^3-1\)
& \(x-1\)
& \(x-1\)
& \(1\)
& \(1\)
& \(\omega+2\)
& \(0\)
& \(2+2u\omega^2\)
& \(2u\)
& \([12,10,3]_{27}\)
\\
\hline

\(27\)
& \(x^3-1\)
& \(x^3-1\)
& \((x-\omega^2)(x-1)\)
& \(x-1\)
& \(1\)
& \(1\)
& \(w-1\)
& \(0\)
& \makecell{\(2-\omega^2(x-1)\)\\
             \(-u(1+\omega)\)}
& \(2u\)
& \([12,9,4]_{27}\)
\\
\hline

\(64\)
& \(x^6-1\)
& \(x^6-1\)
& \(x+1\)
& \(x+1\)
& \(1\)
& \(1\)
& \(\omega\)
& \(0\)
& \(1+u(\omega^2+\omega^3)\)
& \(u\)
& \([24,22,3]_{64}\)
\\
\hline

\(64\)
& \(x^6-1\)
& \(x^6-1\)
& \makecell{\(x^2+\omega^{16}x\)\\
             \(+\omega^{33}\)}
& \makecell{\(x^2+\omega^{16}x\)\\
             \(+\omega^{33}\)}
& \(1\)
& \(1\)
& \makecell{\(\omega^{30}x\)\\
             \(+\omega^3\)}
& \(0\)
& \makecell{\((\omega^3+u\omega^{37})x\)\\
             \(+\omega^{32}+u\omega^{57}\)}
& \makecell{\(u\omega^3x\)\\
             \(+u\omega^{32}\)}
& \([24,20,5]_{64}\)
\\
\hline

\(64\)
& \(x^6-1\)
& \(x^6-1\)
& \makecell{\(x^3+\omega^{28}x^2\)\\
             \(+\omega^{15}x+\omega^{22}\)}
& \makecell{\(x^3+\omega^{28}x^2\)\\
             \(+\omega^{15}x+\omega^{22}\)}
& \(1\)
& \(1\)
& \makecell{\(\omega^{56}x^2+\)\\
             \(\omega^{18}x+\omega^{49}\)}
& \(0\)
& \makecell{\((\omega^{49}+u\omega^{59})x^2\)\\
             \(+(\omega^8+u\omega^{42})x\)\\
             \(+\omega^{54}+u\omega^{16}\)}
& \makecell{\(u\omega^{49}x^2\)\\
             \(+u\omega^8x+u\omega^{54}\)}
& \([24,18,7]_{64}\)
\\
\hline

\end{tabular}
\end{sidewaystable}

\end{example}

\section{Duality of Double Skew Polycyclic Codes Over
\texorpdfstring{$R_{u^2,p^m}$}{R2}}
Throughout this section, we assume that
$f_1(x)=f_2(x)=f(x)$ in
$\mathcal{R}_{u^2,f_1,f_2}^{n_1,n_2}$, and write
\[
\mathcal{R}_{u^2,f}^{n_1,n_2}
=\mathcal{R}_{u^2,f}^{n_1}
\times\mathcal{R}_{u^2,f}^{n_2}
=
\frac{R_{u^2,p^m}[x;\Theta]}{\langle f(x)^{j_1}\rangle}
\times
\frac{R_{u^2,p^m}[x;\Theta]}{\langle f(x)^{j_2}\rangle},
\]
where $n_i=lj_i$ for $i=1,2$ and $l=\deg(f(x))$.
Let $j=\max\{j_1,j_2\}$ and $n=lj$. Define
\[
\varphi:
\mathcal{R}_{u^2,f}^{n_1,n_2}
\times
\mathcal{R}_{u^2,f}^{n_1,n_2}
\longrightarrow
\mathcal{R}_{u^2,f}^{n}
\]
by
\begin{align}\label{def}
\varphi(\mathbf{v}(x),\mathbf{w}(x))
=v(x)w(x)f(x)^{j-j_1}
+v'(x)w'(x)f(x)^{j-j_2}
\pmod{f(x)^j},
\end{align}
where $\mathbf{v}(x)=(v(x)\mid v'(x))$ and
$\mathbf{w}(x)=(w(x)\mid w'(x))$ are elements of
$\mathcal{R}_{u^2,f}^{n_1,n_2}$.
The centrality of $f(x)$ ensures that $\varphi$
is well-defined.

\noindent\textbf{Note.}
It is easy to see that $\varphi$ defined in
\eqref{def} is non-degenerate and left (resp. right)
$R_{u^2,p^m}[x;\Theta]$-linear in its first (resp. second) argument.

Now, we introduce the
annihilator dual of a double skew polycyclic code.

\begin{definition}\label{def:polydual}
Let $\mathcal{I}$ be a double skew polycyclic code
in $\mathcal{R}_{u^2,f}^{n_1,n_2}$. Then the
annihilator dual of $\mathcal{I}$ is defined by
\[
\mathcal{I}^{\perp}
=
\left\{
\mathbf{w}(x)\in\mathcal{R}_{u^2,f}^{n_1,n_2}
\mid
\varphi(\mathbf{v}(x),\mathbf{w}(x))=0,
\ \forall\,\mathbf{v}(x)\in\mathcal{I}
\right\}.
\]
\end{definition}
By the right $R_{u^2,p^m}[x;\Theta]$-linearity of
$\varphi$ in its second argument, $\mathcal{I}^{\perp}$
is a right $R_{u^2,p^m}[x;\Theta]$-submodule of
$\mathcal{R}_{u^2,f}^{n_1,n_2}$.

Since $\mathcal{I}^{\perp}$ is a right
$R_{u^2,p^m}[x;\Theta]$-submodule of
$\mathcal{R}_{u^2,f}^{n_1,n_2}$, by an argument which is used in the proof of Theorem~\ref{thm:generator},
we obtain
\[
\mathcal{I}^{\perp}=\left\langle
(\widehat{F}_1(x)\mid0),
(u\widehat{b}_2(x)\mid0),
(\widehat{\ell}_1(x)\mid\widehat{F}_2(x)),
(\widehat{\ell}_2(x)\mid u\widehat{a}_2(x))
\right\rangle_r,
\]
where $\langle\cdot\rangle_r$ denotes the right
$R_{u^2,p^m}[x;\Theta]$-submodule.

The following lemma will be useful in determining the generator polynomials of $\mathcal{I}^{\perp}$.

\begin{lemma}\label{lem:seporth}
Let $\mathbf{v}(x)=(v(x)\mid v'(x))$ and
$\mathbf{w}(x)=(w(x)\mid w'(x))$ be elements of
$\mathcal{R}_{u^2,f}^{n_1,n_2}$ such that
$\varphi(\mathbf{v}(x),\mathbf{w}(x))=0$.
If $v'(x)=0$ or $w'(x)=0$, then $v(x)w(x)\equiv 0\pmod{f(x)^{j_1}}.$
Similarly, if $v(x)=0$ or $w(x)=0$, then
$v'(x)w'(x)\equiv 0\pmod{f(x)^{j_2}}.$
\end{lemma}
\begin{proof}
Suppose that $v'(x)=0$ or $w'(x)=0$. Since
$\varphi(\mathbf{v}(x),\mathbf{w}(x))=0$, we have
$v(x)w(x)f(x)^{j-j_1}\equiv0\pmod{f(x)^j}.$
Thus, there exists $h(x)\in R_{u^2,p^m}[x;\Theta]$
such that
$\big(v(x)w(x)-h(x)f(x)^{j_1}\big)f(x)^{j-j_1}=0.$
Since $f(x)$ is monic, cancellation of $f(x)^{j-j_1}$
yields $v(x)w(x)\equiv0\pmod{f(x)^{j_1}}.$
Similarly, we can prove the second part.
\end{proof}

Now we recall the lemma over $\mathbb{F}_{p^m}[x;\theta].$
\begin{lemma}[\cite{aydougdu2022double}, Lemma~$2.7$]
\label{lem:gcd-left}
Let $f(x),g(x),h(x),c(x)\in \mathbb{F}_{p^m}[x;\Theta]$, where $c(x)$ is central.
If $f(x)g(x)\equiv0\mod{c(x)}$
and $f(x)h(x)\equiv0\mod{c(x)},$ then $f(x)\gcd_{\ell}\bigl(g(x),h(x)\bigr)
\equiv0\mod{c(x)}.$
\end{lemma}

\begin{remark}
Lemma~\ref{lem:gcd-left} does not hold in general over
$R_{u^2,v^2,p^m}[x;\Theta]$. Indeed, consider
$\Theta=\mathrm{Id}$ and take
$f(x)=u,$ $g(x)=x-1,$ $h(x)=x-1+u,$ and $c(x)=x-1.$ Since $u^2=0$, we have
$f(x)g(x)\equiv f(x)h(x)\equiv0\pmod{c(x)}.$
However, any monic common divisor of $g(x)$ and $h(x)$
must divide $h(x)-g(x)=u$. Consequently,
the monic greatest common left divisor is
$\gcd_l(g(x),h(x))=1$. Thus,
\[
f(x)\gcd\nolimits_l(g(x),h(x))
=u\not\equiv0\pmod{c(x)}.
\]
Hence, the assertion of the lemma~\ref{lem:gcd-left} fails in general
over $R_{u^2,v^2,p^m}[x;\Theta]$.
\end{remark}

We now determine the generator polynomials of the
annihilator dual $\mathcal{I}^{\perp}$ of $\mathcal{I}$.

\begin{theorem}\label{thm:nonseparable}
Let $\mathcal{I}
=\big\langle
(F_1(x)\mid 0),(ub_2(x)\mid 0),
(\ell_1(x)\mid F_2(x)),(\ell_2(x)\mid ua_2(x))
\big\rangle$
be a double skew polycyclic code over $R_{u^2,p^m}$, and
suppose that its annihilator dual is given by
$\mathcal{I}^{\perp}
=\big\langle
(\widehat{F}_1(x)\mid 0),(u\widehat{b}_2(x)\mid 0),
(\widehat{\ell}_1(x)\mid\widehat{F}_2(x)),
(\widehat{\ell}_2(x)\mid u\widehat{a}_2(x))
\big\rangle.$
Let $e_1(x)$ and $e_2(x)$ be the monic generators of
the left ideals \[\left\{
h(x)\in\mathbb{F}_{p^m}[x;\theta]:
(0\mid h(x)+ur(x))\in\mathcal{I}
\text{ for some }r(x)\in\mathbb{F}_{p^m}[x;\theta]
\right\}\]
and $\left\{
h(x)\in\mathbb{F}_{p^m}[x;\theta]:
(0\mid uh(x))\in\mathcal{I}
\right\},$
respectively. Then the generator polynomials of
$\mathcal{I}^{\perp}$ satisfy the following relations:
\begin{enumerate}

\item
$\displaystyle
\widehat{F}_1(x)
=
\frac{\mu(f(x))^{j_1}}
{\gcd_{r}\left(
b_2(x),\mu(\ell_1(x)),\mu(\ell_2(x))
\right)}v_1(x)
+u\widehat{g}_1(x).
$

\item
$\displaystyle
\widehat{F}_2(x)
=
\frac{\mu(f(x))^{j_2}}{e_2(x)}v_2(x)
+u\widehat{g}_2(x).
$

\item
$\displaystyle
\widehat{\ell}_1(x)
=
\frac{\mu(f(x))^{j_1}}{b_2(x)}v_3(x)
+u\widehat{\ell}_{11}(x).
$

\item
$\displaystyle
\widehat{\ell}_2(x)
=
\frac{\mu(f(x))^{j_1}}{b_2(x)}v_4(x)
+u\widehat{\ell}_{21}(x).
$

\item
$\displaystyle
u\widehat{b}_2(x)
=
u\frac{\mu(f(x))^{j_1}}
{\gcd_{r}\left(
b_1(x),\mu(\ell_1(x)),\mu(\ell_2(x))
\right)}v_5(x).
$

\item
$\displaystyle
u\widehat{a}_2(x)
=
u\frac{\mu(f(x))^{j_2}}{e_1(x)}v_6(x).
$

\end{enumerate}
Here, $v_i(x)\in\mathbb{F}_{p^m}[x;\theta]$,
for $1\leq i\leq 6$, and
$\widehat{g}_1(x),\widehat{g}_2(x),
\widehat{\ell}_{11}(x),\widehat{\ell}_{21}(x)
\in\mathbb{F}_{p^m}[x;\theta]$.
\end{theorem}

\begin{proof}
\begin{enumerate}

\item Since $(\widehat{F}_1(x)\mid 0)
\in\mathcal{I}^{\perp}$, it is orthogonal to every
codeword of $\mathcal{I}$. Therefore, by
Definition~\ref{def:polydual}, we have
\[
\begin{aligned}
\varphi\bigl((F_1(x)\mid 0),
(\widehat{F}_1(x)\mid 0)\bigr)
&=\varphi\bigl((ub_2(x)\mid 0),
(\widehat{F}_1(x)\mid 0)\bigr)\\
&=\varphi\bigl((\ell_1(x)\mid F_2(x)),
(\widehat{F}_1(x)\mid 0)\bigr)\\
&=\varphi\bigl((\ell_2(x)\mid ua_2(x)),
(\widehat{F}_1(x)\mid 0)\bigr)\\
&=0.
\end{aligned}
\]
Hence, by Lemma~\ref{lem:seporth}, we obtain
\[
\begin{aligned}
F_1(x)\widehat{F}_1(x)
=ub_2(x)\widehat{F}_1(x)
=\ell_1(x)\widehat{F}_1(x)
=\ell_2(x)\widehat{F}_1(x)=0
\end{aligned}
\]
in $\mathcal{R}_{u^2,f}^{n_1}$.
Since $F_1(x)=b_1(x)+ug_1(x)$ and
$\widehat{F}_1(x)=\widehat{b}_1(x)
+u\widehat{g}_1(x)$, by applying the natural
reduction map $\mu$ and using
$u^2=0$ and $\operatorname{Ann}(u)=\ker(\mu)$,
we obtain $b_1(x)\widehat{b}_1(x)
=b_2(x)\widehat{b}_1(x)
=\mu(\ell_1(x))\widehat{b}_1(x)
=\mu(\ell_2(x))\widehat{b}_1(x)=0$
in $\mathbb{F}_{p^m}[x;\theta]/
\langle\mu(f(x))^{j_1}\rangle$.
Since $b_2(x)\mid_r b_1(x)$ and
$\mathbb{F}_{p^m}[x;\theta]$ is a principal
left ideal domain, by lemma ~\ref{lem:gcd-left}, it follows that
\[
\gcd\nolimits_{r}\left(
b_2(x),\mu(\ell_1(x)),\mu(\ell_2(x))
\right)\widehat{b}_1(x)
\equiv 0 \pmod{\mu(f(x))^{j_1}}.
\]
Consequently, there exists a polynomial
$v_1(x)\in\mathbb{F}_{p^m}[x;\theta]$
such that
\[
\widehat{b}_1(x)
=
\frac{\mu(f(x))^{j_1}}
{\gcd_r\bigl(b_2(x),\mu(\ell_1(x)),
\mu(\ell_2(x))\bigr)}
v_1(x).
\]
Hence,
\[
\widehat{F}_1(x)
=
\frac{\mu(f(x))^{j_1}}{\gcd_r\bigl(b_2(x),\mu(\ell_1(x)),
\mu(\ell_2(x))\bigr)}
v_1(x)+u\widehat{g}_1(x).
\]
\item Let $e_2(x)$ be the monic generator of the left ideal $\left\{
h(x)\in\mathbb{F}_{p^m}[x;\theta]:
(0\mid uh(x))\in\mathcal{I}
\right\}.$
Then $e_2(x)\mid_r\mu(f(x))^{j_2}$ and $(0\mid ue_2(x))\in\mathcal{I}.$
Since
$(\widehat{\ell}_1(x)\mid\widehat{F}_2(x))
\in\mathcal{I}^{\perp}$, it follows that
\[
\varphi\bigl((0\mid ue_2(x)),
(\widehat{\ell}_1(x)\mid\widehat{F}_2(x))\bigr)=0.
\]
Hence, by Lemma~\ref{lem:seporth}, we obtain $ue_2(x)\widehat{F}_2(x)
\equiv 0\pmod{f(x)^{j_2}}.$
Using $\widehat{F}_2(x)=\widehat{a}_1(x)
+u\widehat{g}_2(x)$ and $u^2=0$, we have $ue_2(x)\widehat{a}_1(x)
\equiv 0\pmod{f(x)^{j_2}}.$
Since $\operatorname{Ann}(u)=\ker(\mu)$, it follows that
$e_2(x)\widehat{a}_1(x)
\equiv 0\pmod{\mu(f(x))^{j_2}}.$
As $\mu(f(x))^{j_2}$ is central and
$e_2(x)\mid_r\mu(f(x))^{j_2}$, there exists
$v_2(x)\in\mathbb{F}_{p^m}[x;\theta]$ such that
$\widehat{a}_1(x)
=
\frac{\mu(f(x))^{j_2}}{e_2(x)}v_2(x).$
Consequently,
\[
\widehat{F}_2(x)
=
\frac{\mu(f(x))^{j_2}}{e_2(x)}v_2(x)
+u\widehat{g}_2(x).
\]

\item Since
$(\widehat{\ell}_1(x)\mid\widehat{F}_2(x))
\in\mathcal{I}^{\perp}$, we have
\[
\begin{aligned}
\varphi\bigl((F_1(x)\mid 0),
(\widehat{\ell}_1(x)\mid\widehat{F}_2(x))\bigr)
=0,\quad
\varphi\bigl((ub_2(x)\mid 0),
(\widehat{\ell}_1(x)\mid\widehat{F}_2(x))\bigr)
=0.
\end{aligned}
\]
Hence, by Lemma~\ref{lem:seporth}, it follows that
$F_1(x)\widehat{\ell}_1(x)
\equiv
ub_2(x)\widehat{\ell}_1(x)
\equiv0\pmod{f(x)^{j_1}}.$
Writing
$\widehat{\ell}_1(x)
=\widehat{\ell}_{10}(x)+u\widehat{\ell}_{11}(x)$,
and using $u^2=0$, we obtain
$ub_2(x)\widehat{\ell}_{10}(x)
\equiv0\pmod{f(x)^{j_1}}.$
Consequently,
$b_2(x)\widehat{\ell}_{10}(x)
\equiv0\pmod{\mu(f(x))^{j_1}}.$
Therefore, there exists a polynomial
$v_3(x)\in\mathbb{F}_{p^m}[x;\theta]$
such that $\widehat{\ell}_{10}(x)
=
\frac{\mu(f(x))^{j_1}}{b_2(x)}v_3(x).$
Hence,
\[
\widehat{\ell}_1(x)
=
\frac{\mu(f(x))^{j_1}}{b_2(x)}v_3(x)
+u\widehat{\ell}_{11}(x).
\]

\item Similarly, $\widehat{\ell}_2(x)
=
\frac{\mu(f(x))^{j_1}}{b_2(x)}v_4(x)
+u\widehat{\ell}_{21}(x).$

\item Since $(u\widehat{b}_2(x)\mid 0)
\in\mathcal{I}^{\perp}$, we have
\[
\begin{aligned}
\varphi\bigl((F_1(x)\mid 0),
(u\widehat{b}_2(x)\mid 0)\bigr)
&=\varphi\bigl((\ell_1(x)\mid F_2(x)),
(u\widehat{b}_2(x)\mid 0)\bigr)\\
&=\varphi\bigl((\ell_2(x)\mid ua_2(x)),
(u\widehat{b}_2(x)\mid 0)\bigr)\\
&=0.
\end{aligned}
\]
Hence, by Lemma~\ref{lem:seporth}, we obtain
$F_1(x)u\widehat{b}_2(x)
=\ell_1(x)u\widehat{b}_2(x)
=\ell_2(x)u\widehat{b}_2(x)=0$
in $\mathcal{R}_{u^2,f}^{n_1}$.
Since $u^2=0$ and $\Theta(u)=u$, we have
$ub_1(x)\widehat{b}_2(x)
=u\mu(\ell_1(x))\widehat{b}_2(x)
=u\mu(\ell_2(x))\widehat{b}_2(x)=0.$

Therefore, $\gcd_r\bigl(b_1(x),\mu(\ell_1(x)),
\mu(\ell_2(x))\bigr)\widehat{b}_2(x)
\equiv0\pmod{\mu(f(x))^{j_1}}.$
Consequently, there exists a polynomial
$v_5(x)\in\mathbb{F}_{p^m}[x;\theta]$
such that
\[
\widehat{b}_2(x)
=
\frac{\mu(f(x))^{j_1}}
{\gcd_r\bigl(b_1(x),\mu(\ell_1(x)),
\mu(\ell_2(x))\bigr)}
v_5(x).
\]

\item Let $e_1(x)$ be the monic generator of the left ideal
\[
\left\{
h(x)\in\mathbb{F}_{p^m}[x;\theta]:
(0\mid h(x)+ur(x))\in\mathcal{I}
\text{ for some }r(x)\in\mathbb{F}_{p^m}[x;\theta]
\right\}.
\]
Then $e_1(x)\mid_r\mu(f(x))^{j_2}$ and there exists
$r(x)\in\mathbb{F}_{p^m}[x;\theta]$ such that $(0\mid e_1(x)+ur(x))\in\mathcal{I}.$
Since
$(\widehat{\ell}_2(x)\mid u\widehat{a}_2(x))
\in\mathcal{I}^{\perp}$, it follows that
\[
\varphi\bigl((0\mid e_1(x)+ur(x)),
(\widehat{\ell}_2(x)\mid u\widehat{a}_2(x))\bigr)
=0.
\]
Hence, by Lemma~\ref{lem:seporth}, we obtain
$(e_1(x)+ur(x))u\widehat{a}_2(x)
\equiv 0\pmod{f(x)^{j_2}}.$
Since $u^2=0$ and $\Theta(u)=u$, we have
$ue_1(x)\widehat{a}_2(x)
\equiv 0\pmod{f(x)^{j_2}}.$
Using $\operatorname{Ann}(u)=\ker(\mu)$, it follows that
$e_1(x)\widehat{a}_2(x)
\equiv 0\pmod{\mu(f(x))^{j_2}}.$
Since $\mu(f(x))^{j_2}$ is central and
$e_1(x)\mid_r\mu(f(x))^{j_2}$, there exists
a polynomial $v_6(x)\in\mathbb{F}_{p^m}[x;\theta]$
such that
\[
\widehat{a}_2(x)
=
\frac{\mu(f(x))^{j_2}}{e_1(x)}v_6(x).
\]

\end{enumerate}
\end{proof}

\begin{example}
Let $R_{u^2,2^2}=\mathbb{F}_4+u\mathbb{F}_4$, where
$u^2=0$ and $\mathbb{F}_4=\mathbb{F}_2(\omega)$ with
$\omega^2+\omega+1=0$. Consider the automorphism
$\Theta(a+ub)=a^2+ub^2$. Clearly, $o(\Theta)=2$ and
$\Theta(u)=u$. Let $f(x)=x^{10}+x^8+x^2+1,$
which is central in $R_{u^2,2^2}[x;\Theta]$.
Taking $j_1=j_2=1$ and $n_1=n_2=10$, consider the
double skew polycyclic code
\[
\begin{aligned}
\mathcal{I}=\big\langle
(x^6+x^4+x^2+1\mid 0),
(u(x^4+1)\mid 0),
(x^4+1\mid x^6+x^4+x^2+1),
(u(x^2+1)\mid u(x^4+1))
\big\rangle.
\end{aligned}
\]
Here, $F_1(x)=F_2(x)=x^6+x^4+x^2+1,$ $b_2(x)=a_2(x)=x^4+1,$
$\ell_1(x)=x^4+1,$ and $\ell_2(x)=u(x^2+1).$
Let $J_1=\langle x^6+x^4+x^2+1,u(x^4+1)\rangle,$ $J_2=\langle x^4+1,u(x^2+1)\rangle.$
Then
\[
\mathcal{I}
=\{(c_1+c_2\mid (x^2+1)c_2):
c_1\in J_1,\ c_2\in J_2\}.
\]
Since $J_1\subseteq J_2$, we obtain
$\{c(x):(0\mid c(x))\in\mathcal{I}\}
=(x^2+1)J_1=\langle x^8+1,u(x^6+x^4+x^2+1)\rangle.$
Consequently, $e_1(x)=x^8+1,$ $e_2(x)=x^6+x^4+x^2+1.$
Moreover, since $\mu(\ell_1(x))=x^4+1$ and
$\mu(\ell_2(x))=0$, we have
\[
\begin{aligned}
\gcd\nolimits_r\left(
b_2(x),\mu(\ell_1(x)),\mu(\ell_2(x))
\right)=x^4+1,\quad
\gcd\nolimits_r\left(
b_1(x),\mu(\ell_1(x)),\mu(\ell_2(x))
\right)=x^4+1.
\end{aligned}
\]
The right annihilators of $J_1$ and $J_2$ are
\[
\begin{aligned}
\operatorname{Ann}_r(J_1)
=\langle x^6+x^4+x^2+1,u(x^4+1)\rangle,\quad
\operatorname{Ann}_r(J_2)
=\langle x^8+1,u(x^6+x^4+x^2+1)\rangle.
\end{aligned}
\]
Thus, by the definition of the annihilator dual, it follows that
\[
\begin{aligned}
\mathcal{I}^{\perp}=\big\langle&
(x^8+1\mid 0),
(u(x^6+x^4+x^2+1)\mid 0),
(x^6+x^4+x^2+1\mid x^4+1),
(u(x^4+1)\mid u(x^2+1))
\big\rangle,
\end{aligned}
\]
where the generators are taken with respect to the
right $R_{u^2,2^2}[x;\Theta]$-module.
Hence, the relations established in
Theorem~\ref{thm:nonseparable} are satisfied by taking
$v_1(x)=x^2+1,
v_2(x)=v_3(x)=v_5(x)=v_6(x)=1,
v_4(x)=0,
\widehat{g}_1(x)=\widehat{g}_2(x)
=\widehat{\ell}_{11}(x)=0,
\widehat{\ell}_{21}(x)=x^4+1.$
\end{example}

\section{LCD of Double Skew Polycyclic Codes over \texorpdfstring{$R_{u^2,p^m}$}{R2}}
Linear codes having a trivial intersection with their Euclidean
duals are known as linear complementary dual (LCD)
codes~\cite{Massey92}. These codes have received considerable
attention because of their applications in cryptography,
particularly as countermeasures against side-channel and
fault-injection attacks~\cite{CG16}. The relationship between
LCD cyclic codes over $\mathbb{F}_q$ and reversible cyclic
codes was studied in~\cite{LDS17}. The notion of complementary
duality was subsequently extended to
$\mathbb{Z}_2\mathbb{Z}_4$-additive codes in~\cite{BBDF20}.
Bhowmick et al.~\cite{BBB21} investigated LCD codes over the
mixed alphabet $\mathbb{Z}_2\mathbb{Z}_4$ and discussed their
cryptographic significance. Moreover, criteria for generalized
quasi-cyclic codes to be LCD were established
in~\cite{GOOSSS17}.

Motivated by these studies, we investigate linear complementary
pairs (LCPs) of double skew polycyclic codes over $R_{u^2,p^m}$.
Using their coordinate projections, we establish sufficient
conditions for two such codes to have a trivial intersection
and to form an LCP. As a consequence, we derive sufficient
conditions for double skew polycyclic codes to have a trivial
intersection with their annihilator duals. We continue to use
the notation $\mathcal{R}_{u^2,f_1,f_2}^{n_1,n_2}$ defined
in~\eqref{eq:Rmodule}.

\begin{definition}
Let $\mathcal{I}$ and $\mathcal{J}$ be two double skew
polycyclic codes of length $n_1+n_2$ over $R_{u^2,p^m}$
in $\mathcal{R}_{u^2,f_1,f_2}^{n_1,n_2}$.
The pair $(\mathcal{I},\mathcal{J})$ is called a
\emph{linear complementary pair} (LCP) of double skew
polycyclic codes if
\[
\mathcal{I}\cap\mathcal{J}=\{0\}
\quad\text{and}\quad
\mathcal{I}+\mathcal{J}
=\mathcal{R}_{u^2,f_1,f_2}^{n_1,n_2}.
\]
Equivalently,
$\mathcal{R}_{u^2,f_1,f_2}^{n_1,n_2}
=\mathcal{I}\oplus\mathcal{J}$.

For $f_1(x)=f_2(x)=f(x)$, the code $\mathcal{I}$
is called a \emph{linear complementary dual} (LCD)
code with respect to the annihilator dual if
$\mathcal{I}\cap\mathcal{I}^{\perp}=\{0\},$
where $\mathcal{I}^{\perp}$ denotes the annihilator
dual of $\mathcal{I}$.
\end{definition}
Let
\begin{align}
\mathcal I
=\langle (F_1(x)\mid 0),(ub_2(x)\mid 0), (\ell_1(x)\mid F_2(x)),(\ell_2(x)\mid ua_2(x))\rangle
,\\
\mathcal J
=\langle(G_1(x)\mid 0), (uc_2(x)\mid 0), (m_1(x)\mid G_2(x)), (m_2(x)\mid ud_2(x))\rangle
\end{align}
be two  double skew polycyclic
codes defined in Theorem \ref{thm:mgs}.

In view of Lemma~\ref{lemm:projection}, we have
\begin{align} \label{1}
\mathcal I_{f_1}
=\langle (F_1(x),ub_2(x),\ell_1(x),\ell_2(x))\rangle,\quad
\mathcal J_{f_1}=\langle (G_1(x),uc_2(x),m_1(x),m_2(x))\rangle,
\end{align}
and
\begin{align}\label{2}
\mathcal I_{f_2}
=\langle F_2(x),ua_2(x)\rangle,\quad
\mathcal J_{f_2}=\langle G_2(x),ud_2(x)\rangle.
\end{align}

\begin{theorem}\label{thm:LCP-projections}
Let $\mathcal I$ and $\mathcal J$ be two double skew
polycyclic codes over $R_{u^2,p^m},$
and let $\mathcal I_{f_1},$
$\mathcal J_{f_1},$
$\mathcal I_{f_2},$
$\mathcal J_{f_2}$
be their coordinate projections defined in \eqref{1} and \eqref{2}. If
$\mathcal I_{f_1}
\cap
\mathcal J_{f_1}
=\{0\}$ and $\mathcal I_{f_2}
\cap
\mathcal J_{f_2}
=\{0\},$
then $\mathcal I\cap\mathcal J=\{ 0\}.$

Furthermore, if $|\mathcal I|\,|\mathcal J|
=
\left|
\mathcal R_{u^2,f_1,f_2}^{n_1,n_2}
\right|,$
then $\mathcal R_{u^2,f_1,f_2}^{n_1,n_2}
=
\mathcal I\oplus\mathcal J.$
Consequently, $(\mathcal I,\mathcal J)$ is an LCP of double
skew polycyclic codes.
\end{theorem}
\begin{proof}
Let $\mathbf c(x)=\bigl(c_1(x)\mid c_2(x)\bigr)
\in\mathcal I\cap\mathcal J.$
Since $\mathbf c(x)\in\mathcal I$, there exist polynomials
$p_i(x)\in R_{u^2,p^m}[x;\Theta]$, $1\leq i\leq4$, such that
\[
\begin{aligned}
\mathbf c(x)
={}&p_1(x)\cdot(F_1(x)\mid0)
+p_2(x)\cdot(ub_2(x)\mid0)
+p_3(x)\cdot(\ell_1(x)\mid F_2(x))
+p_4(x)\cdot(\ell_2(x)\mid ua_2(x)).
\end{aligned}
\]
Similarly, since $\mathbf c(x)\in\mathcal J$, there exist
$q_i(x)\in R_{u^2}[x;\Theta]$, $1\leq i\leq4$, such that
\[
\begin{aligned}
\mathbf c(x)
={}&q_1(x)\cdot(G_1(x)\mid0)
+q_2(x)\cdot(uc_2(x)\mid0)+q_3(x)\cdot(m_1(x)\mid G_2(x))
+q_4(x)\cdot(m_2(x)\mid ud_2(x)).
\end{aligned}
\]
Comparing the first coordinates, we obtain
\[
\begin{aligned}
c_1(x)
={}&p_1(x)F_1(x)+p_2(x)ub_2(x)
+p_3(x)\ell_1(x)+p_4(x)\ell_2(x)\\
={}&q_1(x)G_1(x)+q_2(x)uc_2(x)
+q_3(x)m_1(x)+q_4(x)m_2(x)
\pmod{f_1(x)^{j_1}}.
\end{aligned}
\]
Therefore, $c_1(x)\in
\mathcal I_{f_1}
\cap
\mathcal J_{f_1}.$
By hypothesis, $\mathcal I_{f_1}
\cap
\mathcal J_{f_1}
=\{0\},$
and hence $c_1(x)=0
\pmod{f_1(x)^{j_1}}.$
Similarly, comparing the second coordinates gives
\[
\begin{aligned}
c_2(x)
=p_3(x)F_2(x)+p_4(x)ua_2(x)=q_3(x)G_2(x)+q_4(x)ud_2(x)
\pmod{f_2(x)^{j_2}}.
\end{aligned}
\]
It follows that $c_2(x)\in
\mathcal I_{f_2}
\cap
\mathcal J_{f_2}.$
Since $\mathcal I_{f_2}
\cap
\mathcal J_{f_2}
=\{0\},$
we obtain $c_2(x)=0
\pmod{f_2(x)^{j_2}}.$
Consequently, $\mathbf c(x)=(0\mid0)=0,$
and therefore $\mathcal I\cap\mathcal J=\{0\}.$

Moreover, since $\mathcal I$ and $\mathcal J$ are finite
$R_{u^2,p^m}[x;\Theta]$-submodules, we have
$|\mathcal I+\mathcal J|
=\frac{|\mathcal I|\,|\mathcal J|}
     {|\mathcal I\cap\mathcal J|}=|\mathcal I|\,|\mathcal J|.$
If $|\mathcal I|\,|\mathcal J|
=
\bigm|
\mathcal R_{u^2,f_1,f_2}^{n_1,n_2}
\bigm|,$
then $|\mathcal I+\mathcal J|
=
\bigm|
\mathcal R_{u^2,f_1,f_2}^{n_1,n_2}
\bigm|.$
Since $\mathcal I+\mathcal J
\subseteq
\mathcal R_{u^2,f_1,f_2}^{n_1,n_2},$
 implies $\mathcal I+\mathcal J
=
\mathcal R_{u^2,f_1,f_2}^{n_1,n_2}.$
Thus, $\mathcal R_{u^2,f_1,f_2}^{n_1,n_2}
=
\mathcal I\oplus\mathcal J,$
and hence $(\mathcal I,\mathcal J)$ is an LCP of double skew
polycyclic codes.
\end{proof}

\begin{corollary}\label{cor:LCD}
Let $\mathcal{I}$ be a double skew polycyclic code and
let $\mathcal{J}=\mathcal{I}^{\perp}$, where
$\mathcal{I}^{\perp}$ denotes the annihilator dual of
$\mathcal{I}$.
Let
\[
\begin{aligned}
\mathcal{I}_{f_1}
=\langle F_1(x),ub_2(x),\ell_1(x),\ell_2(x)\rangle,\quad
\mathcal{I}_{f_2}
=\langle F_2(x),ua_2(x)\rangle,
\end{aligned}
\]
and
\[
\begin{aligned}
\mathcal{J}_{f_1}
=\langle \widehat{F}_1(x),u\widehat{b}_2(x),
\widehat{\ell}_1(x),\widehat{\ell}_2(x)\rangle,\quad
\mathcal{J}_{f_2}
=\langle \widehat{F}_2(x),u\widehat{a}_2(x)\rangle.
\end{aligned}
\]
Then $\mathcal{I}$ is an LCD code provided that
$\mathcal{I}_{f_1}\oplus\mathcal{J}_{f_1}
=\mathcal{R}_{u^2,f_1}^{n_1}$ and $\mathcal{I}_{f_2}\oplus\mathcal{J}_{f_2}
=\mathcal{R}_{u^2,f_2}^{n_2}.$
\end{corollary}

\begin{proof}
By hypothesis,
$\mathcal{I}_{f_1}\cap\mathcal{J}_{f_1}=\{0\}$
and
$\mathcal{I}_{f_2}\cap\mathcal{J}_{f_2}=\{0\}$.
Consequently,
$\mathcal{I}\cap\mathcal{J}=\{0\}$.
Since $\mathcal{J}=\mathcal{I}^{\perp}$, we obtain
$\mathcal{I}\cap\mathcal{I}^{\perp}=\{0\}$.
Hence, $\mathcal{I}$ is an LCD code.
\end{proof}

\begin{remark}\label{rem:LCP-separable}
Let $\mathcal I$ and $\mathcal J$ be a double skew
polycyclic codes over $R_{u^2,p^m}$
satisfying
\[
\mathcal I_{f_1}\cap\mathcal J_{f_1}=\{0\}
\qquad\text{and}\qquad
\mathcal I_{f_2}\cap\mathcal J_{f_2}=\{0\}.
\]
By Theorem~\ref{thm:LCP-projections}, these conditions imply
that $\mathcal I\cap\mathcal J=\{ 0\}.$
However, in general, they do not guarantee that $\mathcal I+\mathcal J
 =
\mathcal R_{u^2,f_1,f_2}^{n_1,n_2}.$
Consequently, the pair $(\mathcal I,\mathcal J)$ need not be
an LCP of double skew polycyclic codes.
The conclusion does hold when both codes are separable.
Indeed, suppose that
$\mathcal I
 =
\mathcal I_{f_1}\times\mathcal I_{f_2}$ and $\mathcal J
 =
\mathcal J_{f_1}\times\mathcal J_{f_2}.$
If $\mathcal I_{f_1}\oplus\mathcal J_{f_1}
 =
\mathcal R_{u^2,f_1}^{n_1}$ and
$\mathcal I_{f_2}\oplus\mathcal J_{f_2}
 =
\mathcal R_{u^2,f_2}^{n_2},$
then
\[
\begin{aligned}
\mathcal I\oplus\mathcal J
&=
(\mathcal I_{f_1}\oplus\mathcal J_{f_1})
 \times
(\mathcal I_{f_2}\oplus\mathcal J_{f_2})\\
&=
\mathcal R_{u^2,f_1}^{n_1}
 \times
\mathcal R_{u^2,f_2}^{n_2}\\
&=
\mathcal R_{u^2,f_1,f_2}^{n_1,n_2}.
\end{aligned}
\]
Therefore, $(\mathcal I,\mathcal J)$ forms a separable LCP of
double skew polycyclic codes.
Moreover,
$|\mathcal I|=|\mathcal J^\perp|.$
\end{remark}

\begin{remark}\label{rem:special-cases-LCP}
The LCP results obtained above contain several previously studied
families of complementary pairs as special cases. Indeed, if
$\Theta=\operatorname{id}_{R_{u^2,p^m}}$, then $R_{u^2,p^m}[x;\Theta]=R_{u^2,p^m}[x],$
and hence double skew $(\lambda_1,\lambda_2)$-constacyclic codes
reduce to ordinary double $(\lambda_1,\lambda_2)$-constacyclic
codes over $R_{u^2,p^m}$. Therefore, in this case, the preceding results
provide LCP and LCD criteria for double constacyclic codes over
the finite chain ring $R_{u^2,p^m}=\mathbb F_{p^m}+u\mathbb F_{p^m}$ where $u^2=0$,
and are compatible with the general framework of double
constacyclic codes over finite commutative chain rings considered
in \cite{fan2023double}.

If, in addition, the coefficient ring is restricted to
$\mathbb F_{p^m}$, equivalently, all the $u$-components are taken to
be zero, then the corresponding results specialize to LCP and
LCD results for $\mathbb F_{p^m}$-double constacyclic codes studied
in \cite{JS26}. Thus, the present results may be viewed as a
skew and ring-theoretic extension of the corresponding results
over finite fields.

Furthermore, when $\Theta=\operatorname{id}_{R_{u^2,p^m}}$ and $\lambda_1=\lambda_2=1,$ the ambient module becomes
$\frac{R_{u^2,p^m}[x]}{\langle x^\alpha-1\rangle}
\times
\frac{R_{u^2,p^m}[x]}{\langle x^\beta-1\rangle},$
and our results yield LCP and LCD criteria for double cyclic
codes over $R_{u^2,p^m}$. After restricting the alphabet to
$\mathbb F_{p^m}$, one obtains the corresponding results for
$\mathbb F_{p^m}$-double cyclic codes. When $\alpha=\beta$, such
codes can also be regarded as quasi-cyclic codes of index two,
connecting the present results with the LCP results for
quasi-cyclic codes studied in \cite{CGOOS18}.
Similarly, when $\Theta=\operatorname{id}_{R_{u^2,p^m}},$ $\lambda_1=\lambda_2=-1$ gives the corresponding LCP and LCD results for double
negacyclic codes over $R_{u^2,p^m}$.
\end{remark}

\subsection{Gray-LCD codes}

The Gray map establishes a natural connection between
double skew polycyclic codes over $R_{u^2,p^m}$ and
linear codes over $\mathbb{F}_{p^m}$. Since the Gray map
$\Phi$ defined in Section~2 is an
$\mathbb{F}_{p^m}$-linear bijection that preserves the Hamming distance
on $\mathbb{F}_{p^m}$, it is natural to investigate
the LCD property of the resulting Gray images.
In this subsection, we first determine a generator
matrix of the Gray image of a double skew polycyclic
code. We then investigate the Gray-LCD property for
both separable and non-separable double skew
polycyclic codes. Finally, we present several
examples of Gray-LCD codes, including those whose
Gray images are MDS LCD codes over $\mathbb{F}_{p^m}$.

\begin{definition}
Let $\mathcal{I}$ be a double skew polycyclic code over
$R_{u^2,p^m}$ and let $\Phi$ be the Gray map defined in
\eqref{eqation:gray}. The hull of the Gray image
$\Phi(\mathcal{I})$ is defined by
\[
\operatorname{Hull}(\Phi(\mathcal{I}))
=\Phi(\mathcal{I})\cap
\bigl(\Phi(\mathcal{I})\bigr)^\perp,
\]
where $\bigl(\Phi(\mathcal{I})\bigr)^\perp$ denotes
the Euclidean dual of $\Phi(\mathcal{I})$ over
$\mathbb{F}_{p^m}$.
The code $\mathcal{I}$ is called a \emph{Gray-LCD code}
if its Gray image $\Phi(\mathcal{I})$ is an LCD code
over $\mathbb{F}_{p^m}$, that is,
\[
\operatorname{Hull}(\Phi(\mathcal{I}))=\{0\}.
\]
\end{definition}

\begin{definition}
Two linear codes $\mathcal{C}$ and $\mathcal{C}'$ of
length $n$ over $R_{u^2,p^m}$ are said to be
\emph{permutation equivalent} if there exists a
permutation $\pi\in S_n$ such that
$\mathcal{C}'=\sigma(\mathcal{C})$, where
\[
\pi(\mathcal{C})
=
\left\{
(c_{\pi(1)},\ldots,c_{\pi(n)}):
(c_1,\ldots,c_n)\in\mathcal{C}
\right\},
\]
and $S_n$ denotes the symmetric group on $n$ elements.
\end{definition}

\begin{lemma}\label{lem:permutation-gray}
Let $\mathcal{C}$ and $\mathcal{C}'$ be two permutation
equivalent linear codes of length $n$ over
$R_{u^2,p^m}$. Then their Gray images
$\Phi(\mathcal{C})$ and $\Phi(\mathcal{C}')$ are
permutation equivalent over $\mathbb{F}_{p^m}$.
Consequently, $\mathcal{C}$ is Gray-LCD if and only if
$\mathcal{C}'$ is Gray-LCD.
\end{lemma}
\begin{proof}
Suppose that $\mathcal{C}'=\pi(\mathcal{C})$ for some
coordinate permutation $\pi$ of $R_{u^2,p^m}^{n}$.
Since the Gray map $\Phi$ is defined componentwise,
$\pi$ induces a coordinate permutation $\widetilde{\pi}$
of $\mathbb{F}_{p^m}^{2n}$ such that
\[
\Phi(\pi(c))=\widetilde{\pi}(\Phi(c)),
\qquad \text{for all } c\in R_{u^2,p^m}^{n}.
\]
Consequently, $\Phi(\mathcal{C}')
=\widetilde{\pi}(\Phi(\mathcal{C})).$
Since coordinate permutations preserve the Euclidean
inner product, we have
$\bigl(\Phi(\mathcal{C}')\bigr)^\perp
=\widetilde{\pi}\bigl((\Phi(\mathcal{C}))^\perp\bigr).$
Therefore,
\[
\begin{aligned}
\Phi(\mathcal{C}')\cap
\bigl(\Phi(\mathcal{C}')\bigr)^\perp
&=\widetilde{\pi}(\Phi(\mathcal{C}))
\cap\widetilde{\pi}\bigl((\Phi(\mathcal{C}))^\perp\bigr)\\
&=\widetilde{\pi}\left(
\Phi(\mathcal{C})\cap(\Phi(\mathcal{C}))^\perp
\right).
\end{aligned}
\]
As $\widetilde{\pi}$ is bijective and preserves the zero
vector, it follows that
\[
\Phi(\mathcal{C}')\cap(\Phi(\mathcal{C}'))^\perp=\{0\}
\quad\Longleftrightarrow\quad
\Phi(\mathcal{C})\cap(\Phi(\mathcal{C}))^\perp=\{0\}.
\]
Hence, $\mathcal{C}$ is Gray-LCD if and only if
$\mathcal{C}'$ is Gray-LCD.
\end{proof}

\begin{remark}
By Lemma~\ref{lem:permutation-gray},
if $\mathcal{C}$ and $\mathcal{C}'$ are permutation
equivalent codes over $R_{u^2,p^m}$, then
\[
\dim_{\mathbb{F}_{p^m}}
\operatorname{Hull}(\Phi(\mathcal{C}))
=
\dim_{\mathbb{F}_{p^m}}
\operatorname{Hull}(\Phi(\mathcal{C}')).
\]
Thus, the hull dimension of the Gray image is invariant
under permutation equivalence.
\end{remark}

By Theorem~\ref{thm:mgs}, a generator matrix
of $\mathcal{I}$ over $R_{u^2,p^m}$ is obtained by taking
the coefficient vectors of the elements of
$S=S_1\cup S_2\cup S_3\cup S_4$ as its rows.
After suitable elementary row operations and coordinate
permutations, suppose that the generator matrix is
reduced to the following standard form:
\begin{equation}\label{eq:standard-generator}
G=
\left(
\begin{array}{ccc|ccc}
I_{k_1} & A_{11} & A_{12} & 0 & 0 & 0\\
0 & uI_{k_2} & uA_{22} & 0 & 0 & 0\\
0 & C_{12} & C_{13} & I_{k_3} & D_{11} & D_{12}\\
0 & 0 & uC_{23} & 0 & uI_{k_4} & uD_{22}
\end{array}
\right),
\end{equation}
where
\[
\begin{aligned}
k_1&=n_1-\alpha_1, & k_2&=\gamma-\alpha_2,\\
k_3&=n_2-\beta_1, & k_4&=\beta_1-\beta_2.
\end{aligned}
\]
Moreover, $A_{11}\in R_{u^2,p^m}^{k_1\times k_2},$
$A_{12}\in R_{u^2,p^m}^{k_1\times\alpha_2},$
$C_{12}\in R_{u^2,p^m}^{k_3\times k_2},$
$C_{13}\in R_{u^2,p^m}^{k_3\times\alpha_2},$
$D_{11}\in R_{u^2,p^m}^{k_3\times k_4},$
$D_{12}\in R_{u^2,p^m}^{k_3\times\beta_2},$ $A_{22}\in\mathbb{F}_{p^m}^{k_2\times\alpha_2},$
$C_{23}\in\mathbb{F}_{p^m}^{k_4\times\alpha_2},$
and $D_{22}\in\mathbb{F}_{p^m}^{k_4\times\beta_2}.$

\begin{proposition}\label{prop:gray-generator}
Let $\mathcal{I}$ be a double skew polycyclic code over
$R_{u^2,p^m}$ with standard generator matrix $G$ as
given in \eqref{eq:standard-generator}. Then a generator
matrix of the Gray image $\Phi(\mathcal{I})$ over
$\mathbb{F}_{p^m}$ is given by
\[
G_{\Phi}=
\left(
\begin{array}{ccc|ccc}
\Phi(I_{k_1}) & \Phi(A_{11}) & \Phi(A_{12})
& 0 & 0 & 0\\
\Phi(uI_{k_1}) & \Phi(uA_{11}) & \Phi(uA_{12})
& 0 & 0 & 0\\
0 & \Phi(uI_{k_2}) & \Phi(uA_{22})
& 0 & 0 & 0\\
0 & \Phi(C_{12}) & \Phi(C_{13})
& \Phi(I_{k_3}) & \Phi(D_{11}) & \Phi(D_{12})\\
0 & \Phi(uC_{12}) & \Phi(uC_{13})
& \Phi(uI_{k_3}) & \Phi(uD_{11}) & \Phi(uD_{12})\\
0 & 0 & \Phi(uC_{23})
& 0 & \Phi(uI_{k_4}) & \Phi(uD_{22})
\end{array}
\right),
\]
where $\Phi$ is defined in \eqref{eqation:gray}. In particular, $\dim_{\mathbb{F}_{p^m}}\Phi(\mathcal{I})
=2k_1+k_2+2k_3+k_4.$
\end{proposition}

\begin{theorem}
Let $\mathcal{I}$ be a double skew polycyclic code over $R_{u^2,p^m}$, and let
$G_{\Phi}$ be a generator matrix of $\Phi(\mathcal{I})$ over
$\mathbb{F}_{p^m}$. Then $\mathcal{I}$ is Gray-LCD if and only if
$G_{\Phi}G_{\Phi}^{T}$
is nonsingular over $\mathbb{F}_{p^m}$.
\end{theorem}

\begin{proof}
Since $G_{\Phi}$ has full row rank, every codeword of $\Phi(\mathcal{I})$ can be
written uniquely in the form $\mathbf{x}G_{\Phi},$
where $\mathbf{x}$ is a row vector over $\mathbb{F}_{p^m}$.
Now, $\mathbf{x}G_{\Phi}\in\Phi(\mathcal{I})^\perp$
if and only if $\mathbf{x}G_{\Phi}$ is orthogonal to every row of
$G_{\Phi}$. Equivalently, $\mathbf{x}G_{\Phi}G_{\Phi}^{T}=0.$
Thus there exists a nonzero codeword in $\Phi(\mathcal{I})\cap\Phi(\mathcal{I})^\perp$
if and only if there exists a nonzero vector $\mathbf{x}$ satisfying
$\mathbf{x}G_{\Phi}G_{\Phi}^{T}=0.$
Therefore, $\Phi(\mathcal{I})\cap\Phi(\mathcal{I})^\perp=\{0\}$
if and only if $G_{\Phi}G_{\Phi}^{T}$ is non-singular.
\end{proof}

\begin{theorem}\label{thm:separable-gray-lcd}
Let $\mathcal{I}$ be a separable double skew polycyclic
code over $R_{u^2,p^m}$. Then $\mathcal{I}$ is Gray-LCD
if and only if both $\Phi(\mathcal{I}_{f_1})$ and
$\Phi(\mathcal{I}_{f_2})$ are LCD codes over
$\mathbb{F}_{p^m}$.
\end{theorem}

\begin{proof}
Since $\mathcal{I}$ is separable, we have
$\mathcal{I}=\mathcal{I}_{f_1}\times\mathcal{I}_{f_2}$.
By the definition of the Gray map, we obtain
$\Phi(\mathcal{I})
=\Phi(\mathcal{I}_{f_1})\times
\Phi(\mathcal{I}_{f_2}).$
 Therefore, $\bigl(\Phi(\mathcal{I})\bigr)^\perp
=\bigl(\Phi(\mathcal{I}_{f_1})\bigr)^\perp
\times
\bigl(\Phi(\mathcal{I}_{f_2})\bigr)^\perp,$ Consequently,
\[
\begin{aligned}
\Phi(\mathcal{I})\cap
\bigl(\Phi(\mathcal{I})\bigr)^\perp
={}&
\Big(
\Phi(\mathcal{I}_{f_1})\cap
\bigl(\Phi(\mathcal{I}_{f_1})\bigr)^\perp
\Big)\times
\Big(
\Phi(\mathcal{I}_{f_2})\cap
\bigl(\Phi(\mathcal{I}_{f_2})\bigr)^\perp
\Big).
\end{aligned}
\]
Hence, $\Phi(\mathcal{I})\cap
\bigl(\Phi(\mathcal{I})\bigr)^\perp=\{0\}$
if and only if $\Phi(\mathcal{I}_{f_i})\cap
\bigl(\Phi(\mathcal{I}_{f_i})\bigr)^\perp=\{0\},$ $i=1,2.$
Thus, $\mathcal{I}$ is Gray-LCD if and only if both
$\Phi(\mathcal{I}_{f_1})$ and $\Phi(\mathcal{I}_{f_2})$
are LCD codes over $\mathbb{F}_{p^m}$.
\end{proof}
\begin{remark}
By the proof of
Theorem~\ref{thm:separable-gray-lcd}, we have 
\[
\begin{aligned}
\dim_{\mathbb{F}_{p^m}}
\operatorname{Hull}(\Phi(\mathcal{I}))
={}&
\dim_{\mathbb{F}_{p^m}}
\operatorname{Hull}(\Phi(\mathcal{I}_{f_1}))+
\dim_{\mathbb{F}_{p^m}}
\operatorname{Hull}(\Phi(\mathcal{I}_{f_2})).
\end{aligned}
\]
Thus, the hull dimension of the Gray image of a
separable double skew polycyclic code is the sum
of the hull dimensions of the Gray images of its
coordinate projections.
\end{remark}

Recall that an $[n,k,d]_{p^m}$ linear code over
$\mathbb{F}_{p^m}$, where $n$ is the length, $k$ is the
dimension, and $d$ is the minimum Hamming distance,
satisfies the Singleton bound $d\leq n-k+1$.
A linear code attaining this bound is called a
maximum distance separable (MDS) code.

\begin{example}
Let $R_{u^2,3^2}=\mathbb{F}_9+u\mathbb{F}_9$, where
$u^2=0$ and $\mathbb{F}_9=\mathbb{F}_3(\omega)$ with
$\omega^2=2$. Consider the automorphism
$\Theta(a+ub)=a^3+ub^3$, for all $a,b\in\mathbb{F}_9$.
Clearly, $o(\Theta)=2$ and $\Theta(u)=u$.

Taking $j_1=j_2=1$, for the first six codes in
Table~\ref{tab:gray-lcd-polycyclic}, we consider the
defining polynomials
$f_1(x)=x^{n_1}-1,$ $ f_2(x)=x^{n_2}-1.$
For the seventh code, we take $f_1(x)=x^2-1,$ $f_2(x)=x^4+x^2+1,$
whereas for the eighth and ninth codes, we take
$f_1(x)=f_2(x)=x^4+x^2+1.$
By Proposition~\ref{prop:central}, all these defining
polynomials are central in $R_{u^2,3^2}[x;\Theta]$.

Using the Gray map defined in \eqref{eqation:gray}
with $M=\begin{pmatrix}
0&1\\
1&1
\end{pmatrix},$
we obtain some double skew polycyclic codes whose
Gray images are LCD codes over $\mathbb{F}_9$,
as listed in Table~\ref{tab:gray-lcd-polycyclic}.

\begin{sidewaystable}[htbp]
\centering
 \renewcommand{\arraystretch}{1}
\caption{Some Gray-LCD codes obtained from
double skew polycyclic codes over $R_{u^2,3^2}$.}
\label{tab:gray-lcd-polycyclic}
\begin{tabular}{c|c|c|c|c}
\hline
\textbf{S.N.}
&
Generator matrix $G$
&
$(n_1,n_2)$
&
Parameters
&
Remark
\\
\hline

1
&
$\left(
\begin{array}{cc|cc}
2\omega+u
&
2\omega+2\omega u
&
1+\omega+(2+2\omega)u
&
2+\omega
\\
\omega+\omega u
&
\omega+u
&
2+2\omega
&
1+2\omega+(2+\omega)u
\end{array}
\right)$
&
$(2,2)$
&
$[8,3,6]_9$
&
\makecell{MDS\\ LCD}
\\
\hline

2
&
$\left(
\begin{array}{cc|cc}
1+\omega u
&
(2+2\omega)u
&
\omega+u
&
2+2\omega+2u
\\
(2+\omega)u
&
1+2\omega u
&
2+\omega+2u
&
2\omega+u
\\
2+2\omega+(1+2\omega)u
&
1+\omega u
&
(1+\omega)u
&
\omega+(2+2\omega)u
\end{array}
\right)$
&
$(2,2)$
&
$[8,5,4]_9$
&
\makecell{MDS\\ LCD}
\\
\hline

3
&
$\left(
\begin{array}{cc|cc}
1+2\omega u
&
1+(2+2\omega)u
&
2+2\omega+2\omega u
&
2+2\omega+2u
\\
1+(2+\omega)u
&
1+\omega u
&
2+\omega+2u
&
2+\omega+\omega u
\\
1+u
&
\omega+2u
&
1+\omega+2u
&
2\omega+(1+\omega)u
\\
2\omega+2u
&
1+u
&
\omega+(1+2\omega)u
&
1+2\omega+2u
\end{array}
\right)$
&
$(2,2)$
&
$[8,7,2]_9$
&
\makecell{MDS\\ LCD}
\\
\hline

4
&
$\left(
\begin{array}{cc|cccc}
2+2\omega+2u
&
2+\omega+2u
&
1+2u
&
1+2u
&
1+2u
&
1+2u
\\
(2+2\omega)u
&
(2+\omega)u
&
(2+\omega)u
&
(2+2\omega)u
&
(2+\omega)u
&
(2+2\omega)u
\end{array}
\right)$
&
$(2,4)$
&
$[12,3,8]_9$
&
LCD
\\
\hline

5
&
$u\left(
\begin{array}{cccc|cccc}
1&0&0&2
&
2+2\omega&2&2\omega&2+\omega
\\
0&1&0&2
&
1+\omega&1+\omega&2+2\omega&2+2\omega
\\
0&0&1&2
&
1&2\omega&1+\omega&1+2\omega
\end{array}
\right)$
&
$(4,4)$
&
$[16,3,12]_9$
&
LCD
\\
\hline

6
&
$u\left(
\begin{array}{cc|cccccccc}
1&0&
0&0&0&2&1+2\omega&1&1+2\omega&2
\\
0&1&
0&0&0&2+\omega&1+\omega&2+2\omega&
1+2\omega&1+2\omega
\\
0&0&
1&0&0&2+\omega&2+\omega&1+\omega&
2\omega&\omega
\\
0&0&
0&1&0&2+2\omega&1+\omega&1&
2+2\omega&2+\omega
\\
0&0&
0&0&1&1&\omega&1+\omega&
2+2\omega&1+2\omega
\end{array}
\right)$
&
$(2,8)$
&
$[20,5,12]_9$
&
LCD
\\
\hline

7
&
$\left(
\begin{array}{cc|cccc}
2+(1+2\omega)u
&
2+(1+\omega)u
&
\omega+(1+2\omega)u
&
2\omega+(1+\omega)u
&
2\omega+(2+\omega)u
&
\omega+(2+2\omega)u
\\
u
&
u
&
(2+2\omega)u
&
(2+\omega)u
&
(1+\omega)u
&
(1+2\omega)u
\end{array}
\right)$
&
$(2,4)$
&
$[12,3,8]_9$
&
LCD
\\
\hline

8
&
$u\left(
\begin{array}{cccc|cccc}
1&0&2&0
&
1+\omega&2&2+2\omega&1
\\
0&1&0&2
&
2&1+2\omega&1&2+\omega
\end{array}
\right)$
&
$(4,4)$
&
$[16,2,12]_9$
&
LCD
\\
\hline

9
&
$u\left(
\begin{array}{cccc|cccc}
1&0&0&2
&
0&1&1&1
\\
0&1&0&2
&
2\omega&1+\omega&\omega&2+2\omega
\\
0&0&1&2
&
2+\omega&1+2\omega&2+2\omega&1+\omega
\end{array}
\right)$
&
$(4,4)$
&
$[16,3,10]_9$
&
LCD
\\
\hline

\end{tabular}
\end{sidewaystable}

For each code $\mathcal{I}$ listed in
Table~\ref{tab:gray-lcd-polycyclic}, let $G_\Phi$
be a full row rank generator matrix of its Gray image
$\Phi(\mathcal{I})$. Direct computation over
$\mathbb{F}_9$ gives $\det(G_\Phi G_\Phi^T)\neq 0.$
Consequently, all the codes listed in
Table~\ref{tab:gray-lcd-polycyclic} are Gray-LCD codes. 
Moreover, the Gray images of the first three codes
attain the Singleton bound and hence are MDS LCD
codes over $\mathbb{F}_9$.
Moreover, the Gray images of the first three codes
attain the Singleton bound and hence are MDS LCD codes
over $\mathbb{F}_9$.
\end{example}

\section{Conclusion}
In this article, we have studied double skew polycyclic codes over
$R_{u^2,p^m}=\mathbb{F}_{p^{m}}+u\mathbb{F}_{p^{m}}$ with $u^{2}=0$, by viewing as a left $R_{u^2,p^m}[x;\Theta]$-submodules of
$\frac{R_{u^2,p^m}[x;\Theta]}{\langle f_1(x)^{j_1}\rangle}
\times
\frac{R_{u^2,p^m}[x;\Theta]}{\langle f_2(x)^{j_2}\rangle},$
where $\Theta$ is an automorphism of $R_{u^2,p^m}$ satisfying
$\Theta(u)=u$, and $f_1(x)$ and $f_2(x)$ are monic
central polynomials with $n_i=j_i\deg f_i(x)$,
for $i=1,2$. We have classified the generator structures in Theorem~\ref{thm:generator}, formulated a criterion that separates separable codes from non-separable codes in Theorem~\ref{thm:separable}, and identified minimal generating sets in Theorem~\ref{thm:mgs}. Various examples of optimal codes of $R_{u^2,p^m}$-double skew polycyclic codes are given in Table~\ref{tab:optimal-gray-images}. Furthermore, we determine the generator polynomials
of the annihilator duals of double skew polycyclic
codes in Theorem~\ref{thm:nonseparable}. We also
investigate linear complementary pairs of these codes
and establish sufficient conditions for their LCD
property in terms of the LCP properties of their
constituent skew polycyclic codes. In addition, we obtain a generator matrix of the Gray
image in Proposition~\ref{prop:gray-generator} and
characterize the Gray-LCD property of separable double
skew polycyclic codes in
Theorem~\ref{thm:separable-gray-lcd}. Finally,
Table~\ref{tab:gray-lcd-polycyclic} presents several
examples of Gray-LCD codes, including codes whose
Gray images are MDS LCD codes over $\mathbb{F}_{p^m}$.

In the future, it may be worthwhile to determine whether $R_{u^2,p^m}$-double skew polycyclic codes are asymptotically good and to investigate their applicability to quantum-code constructions.

\section*{Acknowledgments} Seema Antil gratefully acknowledges the financial
support received from the Ministry of Education,
Government of India, and partial support under
the FIST program of the Department of Science
and Technology (DST), Government of India
(Reference No. SR/FST/MS-I/2018/22(C)). Manju Khan acknowledges the financial support of ANRF (File no. MTR/2022/000616).
\vspace{0.5cm}

\textbf{Declaration of competing interest}

\vspace{0.5cm}

The authors declare no conflicts of interest.

\bibliographystyle{amsalpha}	\bibliography{SkewConsta}

@book{McD74,
title={Finite rings with identity},
author={McDonald, B.R.},
publisher={Marcel Dekker, New York},
year={1974}
}

@article {HS23,
AUTHOR = {Hesari, R.M. and Samei, K.},
TITLE = {Skew constacyclic codes of lengths {$p^s$} and {$2p^s$} over
{$\Bbb F_{p^m} + u \Bbb F _{p^m} $}},
JOURNAL = {Finite Fields Appl.},
FJOURNAL = {Finite Fields and their Applications},
VOLUME = {91},
YEAR = {2023},
PAGES = {Paper No. 102269, 30},
ISSN = {1071-5797,1090-2465},
MRCLASS = {94B15 (16S36)},

MRREVIEWER = {Xiu\ Sheng\ Liu},
}

@article {BGU07,
	AUTHOR = {Boucher, D. and Geiselmann, W. and Ulmer, F.},
	TITLE = {Skew-cyclic codes},
	JOURNAL = {Appl. Algebra Engrg. Comm. Comput.},
	FJOURNAL = {Applicable Algebra in Engineering, Communication and
	Computing},
	VOLUME = {18},
	YEAR = {2007},
	NUMBER = {4},
	PAGES = {379--389},
	ISSN = {0938-1279,1432-0622},
	MRCLASS = {94B25 (16P10)},

}

@misc{BMO26,
				title={Skew polycyclic over finite chain rings associated to trinomials}, 
				author={Bajalan, M. and  Martínez-Moro, E. and  Ou-azzou, H.},
				year={2026},
				eprint={2605.03164},
				archivePrefix={arXiv},
				primaryClass={cs.IT},
				note = "(preprint), arXiv:2605.03164 [math.GR]",
			}

@article {JLU12,
	AUTHOR = {Jitman, S. and Ling, S. and Udomkavanich, P.},
	TITLE = {Skew constacyclic codes over finite chain rings},
	JOURNAL = {Adv. Math. Commun.},
	FJOURNAL = {Advances in Mathematics of Communications},
	VOLUME = {6},
	YEAR = {2012},
	NUMBER = {1},
	PAGES = {39--63},
	ISSN = {1930-5346,1930-5338},
	MRCLASS = {94B15 (94B60)},
MRREVIEWER = {Mohammed\ M.\ Al-Ashker},

	}

@misc{CAMK26,
	title={Skew Constacyclic Codes Of Length {$np^s$} over {$\frac{\mathbb{F}_{p^m}[u]}{\langle u^k \rangle}$}}, 
	author={Chahal, S. and Antil, S. and Maheshwary, S. and Khan, M.},
	year={2026},
	eprint={2605.15925},
	archivePrefix={arXiv},
	primaryClass={cs.IT},
	note = "(preprint), arXiv:2605.15925 [Cs.IT]",
}

@article{borges2018z,
  title={ {$\Bbb Z_2$}-double cyclic codes},
  author={Borges, J. and Fern{\'a}ndez-C{\'o}rdoba, C. and Ten-Valls, R.},
  journal={Designs, Codes and Cryptography},
  volume={86},
  number={3},
  pages={463--479},
  year={2018},
  publisher={Springer}
}

@article{singh2026double,
  title={Double skew cyclic codes over {$\Bbb F_q+v\Bbb F_q$}},
  author={Singh, A. and Yildirim, T. and Prakash, O.},
  journal={Applicable Algebra in Engineering, Communication and Computing},
  volume={37},
  number={1},
  pages={73--93},
  year={2026},
  publisher={Springer}
}

@article{aydougdu2022double,
  title={Double skew cyclic codes over {$\Bbb F_q$}},
  author={Aydogdu, I. and Hesari, R.M. and Samei, K.},
  journal={Computational and Applied Mathematics},
  volume={41},
  number={3},
  pages = {126},
  year={2022}
}

@article{li2026skew,
  title={Skew polycyclic codes over {$\Bbb F_qR$}},
  author={Li, J. and Tian, Y. and Ma, F.},
  journal={Computational and Applied Mathematics},
  volume={45},
  number={10},
  pages={454},
  year={2026},
  publisher={Springer}
}

@article{gao2016double,
  title={On double cyclic codes over {$\Bbb Z_4$}},
  author={Gao, J. and Shi, M. and Wu, T. and Fu, F. W.},
  journal={Finite Fields and Their Applications},
  volume={39},
  pages={233--250},
  year={2016},
  publisher={Elsevier}
}

@article{hammons1994z,
  title={The {$\Bbb Z_4$} linearity of Kerdock, Preparata, Goethals, and related codes},
  author={Hammons, A. R. and Kumar, P. V. and Calderbank, A. R. and Sloane, N. J. A and Sol{\'e}, P.},
  journal={IEEE Transactions on Information Theory},
  volume={40},
  number={2},
  pages={301--319},
  year={1994},
  publisher={IEEE}
}

@article{wu2022z,
  title={On {$\Bbb Z_2 Z_4$}-additive polycyclic codes and their Gray images},
  author={Wu, R. and Shi, M.},
  journal={Designs, Codes and Cryptography},
  volume={90},
  number={11},
  pages={2551--2562},
  year={2022},
  publisher={Springer}
}

@article{siap2005structure,
  title   = {The structure of generalized quasi-cyclic codes},
  author  = {Siap, I. and Kulhan, N.},
  journal = {Applied Mathematics E-Notes},
  volume  = {5},
  pages   = {24--30},
  year    = {2005}
}

@article{borges2010z2z4,
  title   = {$\mathbb{Z}_{2}\mathbb{Z}_{4}$-linear codes: Generator matrices and duality},
  author  = {Borges, J. and Fern{\'a}ndez-C{\'o}rdoba, C. and Pujol, J. and Rif{\`a}, J. and Villanueva, M.},
  journal = {Designs, Codes and Cryptography},
  volume  = {54},
  number  = {2},
  pages   = {167--179},
  year    = {2010}
}

@article{fan2023double,
  author  = {Fan, Y. and Liu, H.},
  title   = {Double Constacyclic Codes Over Two Finite Commutative Chain Rings},
  journal = {IEEE Transactions on Information Theory},
  volume  = {69},
  number  = {3},
  pages   = {1521--1530},
  year    = {2023},
  doi     = {10.1109/TIT.2022.3215593}
}

@article{gao2020asymptotically,
  author  = {Gao, J. and Hou, X.},
  title   = {$\mathbb{Z}_{4}$-Double Cyclic Codes Are Asymptotically Good},
  journal = {IEEE Communications Letters},
  volume  = {24},
  number  = {8},
  pages   = {1593--1597},
  year    = {2020}
}

@inproceedings{JS26,
  author    = {Jha, A. and Sharma, A. },
  title     = {Some Results on {$\mathbb{F}_q$}-Double Constacyclic
               {LCD} Codes},
  booktitle = {Proceedings of the 2026 IEEE International Symposium
               on Information Theory (ISIT)},
  year      = {2026}
}

@article{CGOOS18,
  author  = {C. Carlet and C. G{\"u}neri and F. {\"O}zbudak
             and B. {\"O}zkaya and P. Sol{\'e}},
  title   = {On Linear Complementary Pairs of Codes},
  journal = {IEEE Trans. Inform. Theory},
  volume  = {64},
  year    = {2018},
  number  = {10},
  pages   = {6583--6589},
  doi     = {10.1109/TIT.2018.2796125}
}

@article{Massey92,
  author  = {J. L. Massey},
  title   = {Linear codes with complementary duals},
  journal = {Discrete Math.},
  volume  = {106/107},
  year    = {1992},
  pages   = {337--342},
  doi     = {10.1016/0012-365X(92)90563-U}
}

@article{CG16,
  author  = {C. Carlet and S. Guilley},
  title   = {Complementary dual codes for counter-measures to
             side-channel attacks},
  journal = {Adv. Math. Commun.},
  volume  = {10},
  year    = {2016},
  number  = {1},
  pages   = {131--150},
  doi     = {10.3934/amc.2016.10.131}
}

@incollection{BBB21,
  author    = {S. Bhowmick and S. Bagchi and R. Bandi},
  title     = {Linear Complementary Dual Codes Over
               {$\mathbb Z_2\mathbb Z_4$}},
  booktitle = {Security and Privacy},
  series    = {Lecture Notes in Electrical Engineering},
  volume    = {744},
  year      = {2021},
  pages     = {119--129},
  publisher = {Springer},
  address   = {Singapore},
  doi       = {10.1007/978-981-33-6781-4_10}
}

@article{LDS17,
  author  = {C. Li and C. Ding and S. Li},
  title   = {{LCD} cyclic codes over finite fields},
  journal = {IEEE Trans. Inform. Theory},
  volume  = {63},
  year    = {2017},
  number  = {7},
  pages   = {4344--4356},
  doi     = {10.1109/TIT.2017.2672961}
}

@article{BBDF20,
  author  = {N. Benbelkacem and J. Borges and S. T. Dougherty
             and C. Fern{\'a}ndez-C{\'o}rdoba},
  title   = {On {$\mathbb Z_2\mathbb Z_4$}-additive complementary
             dual codes and related {LCD} codes},
  journal = {Finite Fields Appl.},
  volume  = {62},
  year    = {2020},
  pages   = {101622},
  doi     = {10.1016/j.ffa.2019.101622}
}

@article{GOOSSS17,
  author  = {C. G{\"u}neri and F. {\"O}zbudak and B. {\"O}zkaya
             and E. Sa{\c{c}}{\i}kara and Z. Sepasdar and P. Sol{\'e}},
  title   = {Structure and performance of generalized
             quasi-cyclic codes},
  journal = {Finite Fields Appl.},
  volume  = {47},
  year    = {2017},
  pages   = {183--202},
  doi     = {10.1016/j.ffa.2017.06.005}
}

@misc{grassl2008bounds,
  author       = {Grassl, M.},
  title        = {Bounds on the Minimum Distance of Linear Codes},
  year         = {2008},
  howpublished = {\url{http://www.codetables.de}},
  note         = {Online database}
}

@article{bosma1997magma,
  author  = {Bosma, W. and Cannon, J. and Playoust, C.},
  title   = {The Magma Algebra System I: The User Language},
  journal = {Journal of Symbolic Computation},
  volume  = {24},
  number  = {3--4},
  pages   = {235--265},
  year    = {1997}
}

@book{Matsumura1989,
  author    = {Matsumura, Hideyuki},
  title     = {Commutative Ring Theory},
  series    = {Cambridge Studies in Advanced Mathematics},
  volume    = {8},
  publisher = {Cambridge University Press},
  year      = {1989}
}

@article{dinh2021f2rs,
  author  = {Dinh, H. Q. and Pathak, S. and Bag, T. and
             Upadhyay, A. K. and Bandi, R. and Yamaka, W.},
  title   = {On {$\mathbb{F}_2RS$}-cyclic codes and their
             applications in constructing optimal codes},
  journal = {Discrete Mathematics},
  volume  = {344},
  number  = {5},
  pages   = {112310},
  year    = {2021}
}

@manual{SageMath,
  author  = {{The Sage Developers}},
  title   = {{SageMath}, the Sage Mathematics Software System},
  version = {9.5},
  year    = {2022},
  url     = {https://www.sagemath.org},
  doi     = {10.5281/zenodo.6259615}
}

		\end{document}